\documentclass[12pt]{article}
\usepackage[letterpaper,margin=1in]{geometry}
\usepackage[T1]{fontenc}
\usepackage[utf8]{inputenc}
\usepackage{lmodern}
\usepackage{microtype}
\usepackage{amsmath,amssymb,amsthm,mathtools}
\usepackage{enumitem}
\usepackage[colorlinks=true,linkcolor=blue!50!black,citecolor=green!40!black,urlcolor=blue!50!black]{hyperref}
\usepackage{xcolor}

\numberwithin{equation}{section}
\newtheorem{theorem}{Theorem}[section]
\newtheorem{lemma}[theorem]{Lemma}
\newtheorem{proposition}[theorem]{Proposition}
\newtheorem{corollary}[theorem]{Corollary}
\newtheorem{assumption}[theorem]{Assumption}
\theoremstyle{definition}
\newtheorem{definition}[theorem]{Definition}
\newtheorem{example}[theorem]{Example}
\newtheorem{remark}[theorem]{Remark}

\newcommand{\R}{\mathbb{R}}
\newcommand{\N}{\mathbb{N}}
\newcommand{\PP}{\mathcal{P}}
\newcommand{\G}{\mathcal{G}}
\newcommand{\K}{\mathbf{K}}
\newcommand{\KK}{\mathcal{K}}
\newcommand{\OO}{\mathcal{O}}
\newcommand{\PiW}{\Pi_W(\mu,\nu)}
\newcommand{\Pimn}{\Pi(\mu,\nu)}
\newcommand{\scal}[2]{\langle #1,#2\rangle}
\newcommand{\abs}[1]{|#1|}
\newcommand{\norm}[1]{\|#1\|}
\DeclareMathOperator{\dom}{dom}
\DeclareMathOperator{\inte}{int}
\DeclareMathOperator{\spt}{spt}
\DeclareMathOperator{\Pro}{Pr}
\DeclareMathOperator{\Lip}{Lip}
\DeclareMathOperator{\osc}{osc}
\DeclareMathOperator{\Graph}{Graph}
\DeclareMathOperator*{\argmax}{argmax}
\DeclareMathOperator{\id}{id}

\title{UNIQUENESS AND DUAL ATTAINMENT FOR CONSTRAINED MONGE--KANTOROVICH PROBLEMS}
\author{\textbf{Abbas Moameni}\thanks{School of Mathematics and Statistics, Carleton University, Ottawa, ON, Canada, momeni@math.carleton.ca}
\qquad \textbf{Remi Yvant Temgoua}\thanks{School of Mathematics and Statistics, Carleton University, Ottawa, ON, Canada, remi.y.temgoua@aims-senegal.org}}
\date{}

\begin{document}
\maketitle

\begin{abstract}
In constrained optimal mass transport problems the dual problem may fail to be attained. In this work we study optimal transportation problems subject to finitely many additional linear constraints on the transport plan. We establish a non-degeneracy condition on the constraint functions under which the dual problem is attained, and we deduce the existence of optimal Kantorovich potentials and Lagrange multipliers. We also treat the boundary case of a single non-negative constraint, for which the non-degeneracy condition fails: we show that a linear error bound, which only involves the constraint and the marginals, guarantees dual attainment with an explicit Lagrange multiplier, and we apply this to the Monge problem for the cost $\|x-y\|$ with an arbitrary norm. Furthermore, we investigate the shape and the uniqueness of solutions of the primal constrained problem. We introduce a notion of $(c,W)$-extremality for the contact set of the cost perturbed by an optimal multiplier, and we show that it implies uniqueness of the optimal plan. If the source marginal is absolutely continuous, a twist condition on the perturbed cost yields a unique optimal plan, concentrated on the graph of a measurable map, while on closed manifolds a subtwist condition yields uniqueness.
\end{abstract}


\section{Introduction and main results}

The theory of optimal transport has become a central topic in analysis, geometry, probability, and partial differential equations, owing to its wide range of applications. Originating from the works of Monge and Kantorovich, the classical optimal transport problem consists in finding a transport between two probability measures that minimizes a prescribed transportation cost. This framework has led to remarkable developments concerning existence, regularity, duality, and uniqueness of optimal transport plans. The latter property is now well understood for unconstrained transport problems, where geometric properties of the cost and the structure of the transport plans, such as $c$-cyclical monotonicity and the twist condition, play a key role. Uniqueness of optimal plans, which need not be concentrated on a graph, was studied through the geometry of their supports by Hestir and Williams \cite{HestirWilliams} and by McCann and Rifford \cite{McCannRifford}, and for continuous cost functions by Moameni and Rifford \cite{MoameniRifford}. Other notable works on uniqueness include \cite{AhmadKimMcCann,CMN,GangboMcCann,McCann95}, as well as extensions to multi-marginal settings by Kim and Pass \cite{KimPass} and by Ahmadpoor and Moameni \cite{AhmadpoorMoameni}.

In many applications one is led to consider transportation problems subject to additional constraints. Such constraints arise in finance \cite{BHP} via the martingale condition, where at each instant the conditional expectation of the target variable equals its current state; in ergodic theory \cite{LopesMengue} and geometry \cite{MoameniInv} through invariance under group actions; and in capacity-constrained transport \cite{KormanMcCannPNAS,KormanMcCannTAMS}, where the density of the plan is dominated by a prescribed function. Motivated by such problems, Zaev \cite{Zaev} introduced a general framework for optimal transport with additional linear constraints, in which admissible plans vanish on a fixed subspace $W$ of test functions. Related duality and structural properties under capacity or density constraints have been further studied in \cite{Bogachev22,BDM,BPR,BP,Doledenok,KMS15,KMSelem,Popova}.

A fundamental difficulty in constrained optimal transport is that \textbf{the dual problem need not be attained}: even when an optimal primal plan exists, there may be no optimal potentials achieving the supremum in the dual formulation. A striking example occurs in martingale optimal transport, where counterexamples in Beiglb\"ock et al.\ \cite{BHP} and Ghoussoub, Kim, and Lim \cite{GKL} show that the dual problem can fail to admit an optimizer. It is therefore natural to look for explicit conditions that guarantee dual attainment, and to ask when optimal plans are unique and what their shape is.

In this paper we address these questions when $W$ is \emph{finite-dimensional}, that is, for finitely many linear constraints on the plan. We stress that the martingale constraint and the invariance constraints mentioned above correspond, in general, to infinite-dimensional spaces $W$, and that capacity constraints are inequality constraints. These problems motivate our study but are not covered by our results.

\subsection{Problem formulation and main results}

Let $X$ and $Y$ be Polish spaces and let $\mu\in\PP(X)$ and $\nu\in\PP(Y)$ be fixed Borel probability measures. We denote by $\Pimn$ the set of all transport plans (couplings) on $X\times Y$ with marginals $\mu$ and $\nu$:
\[
\Pimn=\left\{\gamma\in\PP(X\times Y):\ (\Pro_X)_\sharp\gamma=\mu,\ (\Pro_Y)_\sharp\gamma=\nu\right\},
\]
where $\Pro_X$ and $\Pro_Y$ are the canonical projections. Let $C_b(X\times Y)$ denote the space of bounded continuous functions on $X\times Y$. Fix $F_1,\dots,F_m\in C_b(X\times Y)$, put $F=(F_1,\dots,F_m)$, and define the finite-dimensional constraint space
\[
W=\left\{T\cdot F:\ T=(t_1,\dots,t_m)\in\R^m\right\}\subset C_b(X\times Y).
\]
Let $c:X\times Y\to\R$ be a continuous cost function satisfying the growth condition
\begin{equation}\label{growth}
\begin{gathered}
\abs{c(x,y)}\le a(x)+b(y)\quad\text{on } X\times Y,\\
\text{for some lower semicontinuous } a\in L^1(\mu;[0,\infty)),\ b\in L^1(\nu;[0,\infty)).
\end{gathered}
\end{equation}
We consider the constrained Monge--Kantorovich problem
\begin{equation}\label{primal}
\inf_{\gamma\in\PiW}\int_{X\times Y}c(x,y)\,d\gamma(x,y),
\end{equation}
where
\begin{equation}\label{PiW}
\PiW=\left\{\gamma\in\Pimn:\ \int_{X\times Y}F_k(x,y)\,d\gamma(x,y)=0\quad\forall k=1,\dots,m\right\}.
\end{equation}
The set $\PiW$ may be empty (take $F_1\equiv1$). If it is non-empty, then \eqref{primal} admits a minimizer; see \cite{Zaev} and Lemma~\ref{lem:cont} below.

The dual problem associated with \eqref{primal} is
\begin{equation}\label{dual}
\sup_{\Phi,\Psi,T}\left\{\int_X\Phi\,d\mu+\int_Y\Psi\,d\nu:\ \Phi(x)+\Psi(y)-T\cdot F(x,y)\le c(x,y)\ \ \forall(x,y)\right\},
\end{equation}
where the supremum is taken over $T\in\R^m$ and over functions $\Phi\in L^1(\mu)$, $\Psi\in L^1(\nu)$ with values in $[-\infty,\infty)$. For $T\in\R^m$ we denote the perturbed cost by
\[
c_T(x,y):=c(x,y)+T\cdot F(x,y).
\]
We introduce the following condition on the constraint functions.

\begin{assumption}[Non-degeneracy]\label{ass:nd}
The following condition holds:
\begin{equation}\label{nd}
\sup_{\gamma\in\Pimn}\int_{X\times Y}\scal{\lambda}{F}\,d\gamma>0\qquad\forall\lambda\in\R^m\setminus\{0\}.
\end{equation}
\end{assumption}

Applying \eqref{nd} to $\lambda$ and $-\lambda$, we see that Assumption~\ref{ass:nd} says that, for every non-trivial linear combination $\sum_k\lambda_kF_k$, the integral against couplings of $\mu$ and $\nu$ takes both signs.

Assumption~\ref{ass:nd} excludes redundant constraints, for instance linearly dependent functions $F_k$, but this is not a restriction. If $\int\scal\lambda F\,d\gamma=0$ for all $\gamma\in\Pimn$ and some $\lambda$ with $\lambda_k\neq0$, then the $k$-th constraint in \eqref{PiW} follows from the others and can be dropped without changing $\PiW$. After finitely many steps no such $\lambda\ne0$ is left, and Assumption~\ref{ass:nd} has to be checked for the remaining constraints only. If no constraint remains, then \eqref{primal} is the classical Monge--Kantorovich problem, and the results below hold with $T_0=0$.

We will see in Lemma~\ref{lem:ri} that Assumption~\ref{ass:nd} implies in particular that $\PiW\neq\emptyset$. Our first main result is the following.

\begin{theorem}[Dual attainment]\label{thm:dual}
Suppose that Assumption~\ref{ass:nd} holds. Then $\PiW\ne\emptyset$, there is no duality gap between \eqref{primal} and \eqref{dual}, and there exists a triple $(\Phi,\Psi,T_0)$ maximizing \eqref{dual} such that
\begin{equation}\label{conj}
\Phi(x)=\inf_{y\in Y}\{c_{T_0}(x,y)-\Psi(y)\},\qquad \Psi(y)=\inf_{x\in X}\{c_{T_0}(x,y)-\Phi(x)\}.
\end{equation}
Moreover, a plan $\gamma\in\PiW$ is a minimizer of \eqref{primal} if and only if $\gamma(\G)=1$, where $\G$ is the contact set
\begin{equation}\label{contact}
\G:=\left\{(x,y)\in X\times Y:\ \Phi(x)+\Psi(y)=c_{T_0}(x,y)\right\}.
\end{equation}
\end{theorem}

To prove Theorem~\ref{thm:dual} we use a convex-analytic approach centered on the value function
\begin{equation}\label{J}
J(u)=\inf\left\{\int_{X\times Y}c\,d\gamma:\ \gamma\in\Pimn,\ \int_{X\times Y}F\,d\gamma=u\right\},\qquad u\in\R^m,\quad \inf\emptyset=+\infty.
\end{equation}
We show that Assumption~\ref{ass:nd} is equivalent to $0\in\inte(\dom J)$, which guarantees that $\partial J(0)\ne\emptyset$. An element $-T_0\in\partial J(0)$ provides an optimal vector of Lagrange multipliers.

Assumption~\ref{ass:nd} is a constraint qualification of Slater type, and such conditions are classical in convex duality. In transport problems, Carlier, Malamut, and Sylvestre \cite{CMS} recently introduced a qualification condition yielding dual attainment for weak optimal transport with moment constraints imposed on the conditional measures $\gamma_x$ for $\mu$-a.e.\ $x$, which include the martingale constraint. Halaseh, Magron, and Skomra \cite{HMS} proved dual attainment for generalized moment problems with polynomial data on compact semialgebraic sets under a relative interior assumption. Theorem~\ref{thm:dual} is of a different nature, since the constraints in \eqref{PiW} are imposed on the plan and not on its conditional measures, both marginals are prescribed, and the spaces $X$ and $Y$ are general Polish spaces. To the best of our knowledge, it is the first result of this kind in the framework of \cite{Zaev}.

\paragraph{The boundary case.} Assumption~\ref{ass:nd} excludes one-signed constraints. Consider a single constraint ($m=1$) given by a function $f\in C_b(X\times Y)$ with $f\ge0$, and assume that $\PiW\neq\emptyset$. Then the admissible plans are exactly the couplings supported in the closed set $\{f=0\}$, and for $\lambda=-1$ the supremum in \eqref{nd} is non-positive, so Assumption~\ref{ass:nd} never holds. In terms of the value function, $\dom J=[0,u_{\max}]$ and $0$ is a boundary point of $\dom J$. In Section~\ref{sec:boundary} we replace Assumption~\ref{ass:nd} by a \emph{linear error bound}: every coupling $\gamma$ can be moved into the constraint set at a transport cost (measured by a Kantorovich--Rubinstein distance on $\PP(X\times Y)$) at most $\kappa\int f\,d\gamma$, where $\kappa>0$. This condition only involves $f$, $\mu$, and $\nu$. We show that it guarantees dual attainment for every Lipschitz cost $c$, with the explicit multiplier $t_0=\kappa\Lip(c)$ (Theorem~\ref{thm:boundary}). A total variation version gives the multiplier $t_0=\frac12\kappa\osc(c)$ for bounded costs (Corollary~\ref{cor:tv}). We illustrate these results with the diagonal constraint $f(x,y)=\rho(x,y)$ and with a constraint built from Kantorovich potentials for the cost $\norm{x-y}$, where $\norm\cdot$ is an arbitrary norm on $\R^N$. For the latter, when the marginals are finitely supported, we obtain an explicit multiplier for every cost (Corollary~\ref{cor:discrete}). Finally, in Section~\ref{sec:monge} we apply these results to the Monge problem for the cost $\norm{x-y}$. We show that dual attainment for a strictly convex secondary cost yields a Monge solution for every norm (Theorem~\ref{thm:mongemult}), and we discuss how attainment depends on the norm and on the function which describes the constraint (Example~\ref{ex:shear} and Theorem~\ref{thm:sqrt}).

\paragraph{Uniqueness.} Next, we address the uniqueness and the shape of solutions. Let $X$ and $Y$ be compact metric spaces, and let $(\Phi,\Psi,T_0)$ be a maximizer of \eqref{dual} satisfying \eqref{conj}, with contact set $\G$ as in \eqref{contact}. In this case $\Phi$ and $\Psi$ are continuous (Lemma~\ref{lem:contpot}), so $\G$ is compact and, for every $x\in X$, the set
\[
\Gamma(x):=\{y\in Y:\ (x,y)\in\G\}
\]
is non-empty and compact. For $\beta\in C(Y)$ and $x\in X$ we put
\begin{equation}\label{Rbeta}
R_\beta(x):=\argmax_{y\in\Gamma(x)}\left\{c_{T_0}(x,y)-\beta(y)\right\}\ne\emptyset .
\end{equation}

\begin{definition}[$(c,W)$-extreme contact sets]\label{def:extreme}
The contact set $\G$ is called \emph{$(c,W)$-extreme} if there exist $\beta\in C(Y)$ and Borel sets $M\subset X$ and $N\subset Y$ with $\mu(M)=\nu(N)=1$ such that, for all distinct points $x_1,x_2\in M$,
\begin{equation}\label{extreme}
\left(\Gamma(x_1)\setminus\{y_1\}\right)\cap\left(\Gamma(x_2)\setminus\{y_2\}\right)\cap N=\emptyset
\qquad\forall\, y_1\in R_\beta(x_1),\ \forall\, y_2\in R_\beta(x_2).
\end{equation}
\end{definition}

Several comments are in order. First, the constraint space $W$ enters Definition~\ref{def:extreme} through the optimal multiplier $T_0$, both in the contact set $\G$ and in the maximization \eqref{Rbeta}, which involves the perturbed cost $c_{T_0}$ and not $c$ alone. Example~\ref{ex:counter} shows that uniqueness fails in general if $c_{T_0}$ is replaced by $c$ in \eqref{Rbeta}. Secondly, the function $\beta$ reflects the invariance of the problem: replacing $c$ by $c-\beta$ changes the cost of every coupling by the same constant $-\int\beta\,d\nu$, and changes neither the minimizers of \eqref{primal} nor, after replacing $\Psi$ by $\Psi-\beta$, the contact set. Finally, when $W=\{0\}$ and $\beta=0$, condition \eqref{extreme} is the $c$-extremality condition of Moameni and Rifford \cite{MoameniRifford} for the contact set.

\begin{theorem}[Uniqueness]\label{thm:unique}
Let $X$ and $Y$ be compact metric spaces and let $c:X\times Y\to\R$ be continuous. Suppose that Assumption~\ref{ass:nd} holds, and let $(\Phi,\Psi,T_0)$ be a maximizer of \eqref{dual} satisfying \eqref{conj}. If its contact set $\G$ is $(c,W)$-extreme, then the constrained problem \eqref{primal} has a unique minimizer $\gamma_0$. Moreover, $\gamma_0$ is the only element of $\Pimn$ with $\gamma_0(\G)=1$.
\end{theorem}

We next give two situations in which uniqueness can be verified. The following regularity condition will be used:
\begin{enumerate}[label=\textbf{(R)},leftmargin=3em]
\item\label{R} $U$ is an open subset of $\R^N$ or a smooth closed Riemannian manifold of dimension $N\ge1$, $X\subset U$ is compact, $Y$ is a compact metric space, and $c,F_1,\dots,F_m$ extend to continuous functions on $U\times Y$ which are differentiable in $x$, with $\nabla_xc,\nabla_xF_k$ continuous on $U\times Y$.
\end{enumerate}

\begin{definition}\label{def:twist}
Let \ref{R} hold and let $T\in\R^m$.
\begin{enumerate}[label=(\alph*)]
\item $c_T$ satisfies the \emph{twist condition} on $X$ if for every $x\in X$ the map $y\mapsto\nabla_xc_T(x,y)$ is injective on $Y$.
\item Let $X=U$ be a closed manifold. Then $c_T$ satisfies the \emph{subtwist condition} if for all $y_1\ne y_2$ in $Y$ the function $x\mapsto c_T(x,y_1)-c_T(x,y_2)$ has no critical points on $X$ other than at most one global minimum point and at most one global maximum point.
\end{enumerate}
\end{definition}

The twist condition on $X$ means that for $y_1\neq y_2$ the function $x\mapsto c_T(x,y_1)-c_T(x,y_2)$ has no critical points in $X$. When $X=U$ is a closed manifold and $Y$ has at least two points this is impossible, since a $C^1$ function on a closed manifold has a minimum and a maximum. This is the reason for considering the subtwist condition of \cite{AhmadKimMcCann,CMN} in that case.

\begin{corollary}[Shape of the solution]\label{cor:twist}
Suppose that \ref{R} holds with $U\subset\R^N$ open, that $\mu$ is absolutely continuous with respect to the Lebesgue measure, that Assumption~\ref{ass:nd} holds, and that $c_T$ satisfies the twist condition on $X$ for every $T\in\R^m$. Then \eqref{primal} has a unique minimizer, and it is concentrated on the graph of a Borel map.
\end{corollary}

\begin{corollary}[Uniqueness on closed manifolds]\label{cor:subtwist}
Suppose that \ref{R} holds with $X=U$ a closed manifold, that $\mu$ is absolutely continuous with respect to the Riemannian volume, that Assumption~\ref{ass:nd} holds, and that $c_T$ satisfies the subtwist condition for every $T\in\R^m$. Then the contact set $\G$ is $(c,W)$-extreme, and \eqref{primal} has a unique minimizer.
\end{corollary}

In both corollaries it is enough to assume the (sub)twist condition for one optimal multiplier $T=T_0$. Since $T_0$ is not known in general, we state it for all $T$. Under the subtwist condition the minimizer need not be concentrated on a graph, as is already the case for unconstrained problems \cite{CMN}.

\subsection{Examples}\label{sec:examples}

We illustrate the problem with two simple examples. We use the quadratic cost $c(x,y)=\abs{x-y}^2$ and a single constraint
\[
F(x,y)=\scal{x}{Ay},\qquad A\in\R^{N\times N},\quad A^t=-A .
\]
The general case of several skew-symmetric matrices is considered in Section~\ref{sec:applications}.

\subsubsection{Zero average angular momentum}
Take $N=2$ and
\[
A=\begin{pmatrix}0&1\\-1&0\end{pmatrix},\qquad F(x,y)=\scal{x}{Ay}=x_1y_2-x_2y_1=\det(x,y).
\]
The expression $x_1y_2-x_2y_1$ represents the angular momentum-type pairing between two position vectors. Thus the constraint
\[
\int\det(x,y)\,d\gamma=0
\]
selects transport plans with zero average angular momentum. This is natural in situations where one wants to transport mass without introducing a preferred direction of rotation. For example, among all plans transporting $\mu$ to $\nu$, one may wish to minimize the quadratic transportation energy while ruling out plans that generate a net clockwise or counterclockwise bias.

\subsubsection{Zero average symplectic pairing}
We now consider an optimal transport problem of Hamiltonian type. For $N=2n$, $n\in\N$, consider the standard symplectic matrix
\[
A=\begin{pmatrix}0&I_n\\-I_n&0\end{pmatrix},
\]
where $I_n$ denotes the $n\times n$ identity matrix. Then $A^t=-A$ and $\omega(x,y):=\scal{x}{Ay}$ is the standard symplectic form on $\R^{2n}$. The constrained transport problem reads
\[
\inf\left\{\int\abs{x-y}^2\,d\gamma:\ \gamma\in\Pimn,\ \int\omega(x,y)\,d\gamma=0\right\}.
\]
This is an optimal transport problem with zero average symplectic pairing between source and target variables. Such a constraint is natural in Hamiltonian or symplectic settings, where $\omega$ is the fundamental antisymmetric structure. For $n=1$ we recover the angular momentum constraint.

\subsubsection{Verification of Assumption~\ref{ass:nd}}\label{sec:verif}
Assumption~\ref{ass:nd} depends on the marginals $\mu$ and $\nu$. Since $m=1$, it holds as soon as there exist $\gamma_1,\gamma_2\in\Pimn$ such that
\begin{equation}\label{signs}
\int F\,d\gamma_1<0<\int F\,d\gamma_2 .
\end{equation}
Indeed, for $\lambda>0$ we have $\sup_\gamma\int\lambda F\,d\gamma\ge\lambda\int F\,d\gamma_2>0$, and for $\lambda<0$ we have $\sup_\gamma\int\lambda F\,d\gamma\ge\lambda\int F\,d\gamma_1>0$. We treat the symplectic constraint in $\R^{2n}$, which contains the angular momentum constraint as the case $n=1$. We write $x=(x',x'')$ with $x',x''\in\R^n$, so that
\[
Ax=(x'',-x'),\qquad A^tA=I_{2n},\qquad A^2=-I_{2n},\qquad \omega(x,y)=\scal{x'}{y''}-\scal{x''}{y'}.
\]

\begin{example}[Uniform marginals on a cube]\label{ex:cube}
Let $X=Y=[-1,1]^{2n}$ and let $\mu=\nu$ be the normalized Lebesgue measure, $d\mu=2^{-2n}dx$. The maps $S_1(x)=Ax$ and $S_2(x)=-Ax$ are linear isometries which preserve the cube, so $(S_i)_\sharp\mu=\mu=\nu$ and $\gamma_i:=(\id,S_i)_\sharp\mu\in\Pimn$. Since
\[
\omega(x,S_1x)=\scal{x}{A^2x}=-\abs{x}^2,\qquad \omega(x,S_2x)=\abs{x}^2,
\]
and $\int x_j^2\,d\mu=\frac12\int_{-1}^1t^2\,dt=\frac13$ for $j=1,\dots,2n$, we obtain
\[
\int\omega\,d\gamma_1=-\frac{2n}3<0<\frac{2n}3=\int\omega\,d\gamma_2 .
\]
So \eqref{signs}, and hence Assumption~\ref{ass:nd}, holds. Note however that, whenever $\mu=\nu$, the constraint is inactive for the quadratic cost: the plan $(\id,\id)_\sharp\mu$ has zero cost and satisfies the constraint, because $\scal{x}{Ax}=0$.
\end{example}

\begin{example}[An active constraint]\label{ex:active}
Let $X=[-2,2]^n\times[-1,1]^n$, let $\mu$ be the normalized Lebesgue measure on $X$, and let $\nu=P_\sharp\mu$, $Y=P(X)$, where
\[
P=\begin{pmatrix}2I_n&I_n\\I_n&2I_n\end{pmatrix},\qquad Px=(2x'+x'',\,x'+2x'').
\]
The matrix $P$ is symmetric and positive definite, so $P$ is the gradient of a convex function and, by Brenier's theorem \cite{Brenier}, $\gamma_P:=(\id,P)_\sharp\mu$ is the unique optimal plan for the unconstrained problem. Moreover,
\[
\omega(x,Px)=\scal{x'}{x'+2x''}-\scal{x''}{2x'+x''}=\abs{x'}^2-\abs{x''}^2,
\qquad
\int\omega\,d\gamma_P=n\left(\frac43-\frac13\right)=n>0 .
\]
Since $\mu$ is invariant under $x\mapsto-x$, the plan $\gamma_{-P}:=(\id,-P)_\sharp\mu$ also belongs to $\Pimn$, and $\int\omega\,d\gamma_{-P}=-n<0$. Thus Assumption~\ref{ass:nd} holds, while the unconstrained optimal plan is not admissible. By Theorem~\ref{thm:dual} there is an optimal multiplier $T_0$, and necessarily $T_0\ne0$: if $T_0=0$, then every minimizer of \eqref{primal} would be concentrated on the contact set of the unconstrained problem, hence would be equal to $\gamma_P$.
\end{example}

The paper is organized as follows. In Section~\ref{sec:dual} we prove Theorem~\ref{thm:dual}. In Section~\ref{sec:unique} we prove Theorem~\ref{thm:unique} and Corollaries~\ref{cor:twist} and~\ref{cor:subtwist}, and we give an example showing the role of the multiplier in Definition~\ref{def:extreme}. In Section~\ref{sec:applications} we apply these results to the quadratic cost with skew-symmetric constraints, on compact subsets of $\R^N$ and on spheres. Finally, in Section~\ref{sec:boundary} we study the boundary case of a single non-negative constraint and its application to the Monge problem.

\section{Dual attainment: proof of Theorem~\ref{thm:dual}}\label{sec:dual}

Throughout this section $X$ and $Y$ are Polish spaces and $c$ satisfies \eqref{growth}. We define
\begin{equation}\label{K}
\K:=\left\{\int_{X\times Y}F\,d\gamma:\ \gamma\in\Pimn\right\}\subset\R^m .
\end{equation}

\begin{lemma}\label{lem:cont}
The map $\gamma\mapsto\int c\,d\gamma$ is finite and continuous on $\Pimn$ for the weak topology. Consequently, $\K$ is a non-empty compact convex set, the infimum in \eqref{J} is attained for every $u\in\K$, and $J:\R^m\to(-\infty,+\infty]$ is a proper, convex, and lower semicontinuous function with $\dom J=\K$.
\end{lemma}

\begin{proof}
For $r>0$ let $c_r:=\max\{-r,\min\{c,r\}\}\in C_b(X\times Y)$. If $s,t\ge0$ and $s+t>r$, then $s+t\le2\max\{s,t\}$ and $\max\{s,t\}>r/2$. Hence, by \eqref{growth}, for every $\gamma\in\Pimn$,
\[
\int\abs{c-c_r}\,d\gamma\le\int_{\{a+b>r\}}(a(x)+b(y))\,d\gamma\le2\int_{\{a>r/2\}}a\,d\mu+2\int_{\{b>r/2\}}b\,d\nu ,
\]
and the right-hand side tends to $0$ as $r\to\infty$, uniformly in $\gamma$. So $\gamma\mapsto\int c\,d\gamma$ is a uniform limit of the weakly continuous functions $\gamma\mapsto\int c_r\,d\gamma$, and is therefore continuous.

By Prokhorov's theorem $\Pimn$ is weakly compact, and it is convex and contains $\mu\otimes\nu$. Since $\gamma\mapsto\int F\,d\gamma$ is affine and weakly continuous, $\K$ is non-empty, compact, and convex. For $u\in\K$ the set $\{\gamma\in\Pimn:\int F\,d\gamma=u\}$ is non-empty and weakly compact, so the infimum in \eqref{J} is attained and finite, while $J(u)=+\infty$ for $u\notin\K$. For the convexity, let $u,\bar u\in\K$ and $\lambda\in[0,1]$, and let $\gamma,\bar\gamma$ be optimal for $J(u)$ and $J(\bar u)$. Then $\gamma_\lambda:=\lambda\gamma+(1-\lambda)\bar\gamma\in\Pimn$ satisfies $\int F\,d\gamma_\lambda=\lambda u+(1-\lambda)\bar u$, so
\[
J(\lambda u+(1-\lambda)\bar u)\le\int c\,d\gamma_\lambda=\lambda\int c\,d\gamma+(1-\lambda)\int c\,d\bar\gamma=\lambda J(u)+(1-\lambda)J(\bar u).
\]
For the lower semicontinuity, let $u_n\to u$ in $\R^m$. We may assume that $\liminf_nJ(u_n)<\infty$ and, passing to a subsequence, that $J(u_n)$ converges to this lower limit and $u_n\in\K$ for all $n$. Let $\gamma_n$ be optimal for $J(u_n)$. By compactness we may also assume that $\gamma_n\rightharpoonup\gamma\in\Pimn$. Then $\int F\,d\gamma=\lim_nu_n=u$, and by the continuity proved above
\[
J(u)\le\int c\,d\gamma=\lim_{n\to\infty}\int c\,d\gamma_n=\lim_{n\to\infty}J(u_n).\qedhere
\]
\end{proof}

\begin{lemma}\label{lem:ri}
Assumption~\ref{ass:nd} holds if and only if $0\in\inte(\K)$. In particular, it implies that $\PiW\neq\emptyset$.
\end{lemma}

\begin{proof}
By \eqref{K}, Assumption~\ref{ass:nd} says that $\sup_{u\in\K}\scal\lambda u>0$ for every $\lambda\in\R^m\setminus\{0\}$.

Suppose that $0\notin\inte(\K)$. Since $\K$ is convex, the separation theorem \cite[Section 11]{Rockafellar} gives $\lambda\ne0$ with $\scal\lambda u\le0$ for all $u\in\K$. So Assumption~\ref{ass:nd} fails.

Conversely, if $0\in\inte(\K)$ and $\lambda\ne0$, then $\varepsilon\lambda\in\K$ for some $\varepsilon>0$, and $\scal\lambda{\varepsilon\lambda}=\varepsilon\abs\lambda^2>0$. So Assumption~\ref{ass:nd} holds. The last assertion follows since $0\in\K$ if and only if $\PiW\ne\emptyset$.
\end{proof}

For $T\in\R^m$ we set
\begin{equation}\label{H}
H(T):=\inf_{\gamma\in\Pimn}\int_{X\times Y}c_T\,d\gamma .
\end{equation}
Since $F$ is bounded, $\abs{c_T(x,y)}\le(a(x)+\abs T\norm F_\infty)+b(y)$, so $c_T$ satisfies \eqref{growth} as well. By the Kantorovich duality theorem \cite[Theorem 5.10]{Villani},
\begin{equation}\label{Kdual}
H(T)=\max\left\{\int_X\Phi\,d\mu+\int_Y\Psi\,d\nu:\ \Phi\in L^1(\mu),\ \Psi\in L^1(\nu),\ \Phi+\Psi\le c_T\text{ on }X\times Y\right\},
\end{equation}
and the maximum is attained by a pair $(\Phi,\Psi)$ satisfying \eqref{conj} with $T_0$ replaced by $T$. In particular, the value of the dual problem \eqref{dual} is equal to $\sup_{T\in\R^m}H(T)$.

\begin{lemma}\label{lem:HJ}
For every $T\in\R^m$,
\begin{equation}\label{HJ}
H(T)=\inf_{u\in\R^m}\{J(u)+T\cdot u\}\le J(0).
\end{equation}
If $J(0)<\infty$ and $T_0\in\R^m$, then $H(T_0)=J(0)$ if and only if $-T_0\in\partial J(0)$.
Moreover,
\begin{equation}\label{nogap}
\sup_{T\in\R^m}H(T)=J(0).
\end{equation}
So there is never a duality gap between \eqref{primal} and \eqref{dual}, whether or not Assumption~\ref{ass:nd} holds, and if $\PiW\ne\emptyset$, then \eqref{dual} is attained with the multiplier $T_0$ if and only if $-T_0\in\partial J(0)$.
\end{lemma}

\begin{proof}
Splitting the infimum in \eqref{H} according to the value of $\int F\,d\gamma$ gives
\[
H(T)=\inf_{u\in\K}\ \inf_{\substack{\gamma\in\Pimn\\\int F\,d\gamma=u}}\left\{\int c\,d\gamma+T\cdot u\right\}=\inf_{u\in\K}\{J(u)+T\cdot u\}=\inf_{u\in\R^m}\{J(u)+T\cdot u\},
\]
and choosing $u=0$ gives $H(T)\le J(0)$. So $H(T_0)=J(0)$ if and only if $J(u)+T_0\cdot u\ge J(0)$ for all $u\in\R^m$, which is the definition of $-T_0\in\partial J(0)$.

By \eqref{HJ}, $H(T)=-J^*(-T)$, where $J^*$ is the convex conjugate of $J$. Since $J$ is proper, convex, and lower semicontinuous by Lemma~\ref{lem:cont}, the Fenchel--Moreau theorem \cite[Theorem 12.2]{Rockafellar} gives
\[
J(0)=J^{**}(0)=\sup_{T\in\R^m}\{-J^*(-T)\}=\sup_{T\in\R^m}H(T),
\]
which is \eqref{nogap}. By \eqref{Kdual}, the value of \eqref{dual} is $\sup_TH(T)$, and \eqref{dual} is attained with the multiplier $T_0$ if and only if $H(T_0)=\sup_TH(T)=J(0)$. So the last assertion follows from the first part.
\end{proof}

\begin{proof}[Proof of Theorem~\ref{thm:dual}]
By Lemma~\ref{lem:ri} we have $0\in\inte(\K)$ and $\PiW\ne\emptyset$, and by Lemma~\ref{lem:cont} $J$ is a proper convex function with $\dom J=\K$. Hence $\partial J(0)\neq\emptyset$ by \cite[Theorem 23.4]{Rockafellar}. Choose $T_0\in\R^m$ with $-T_0\in\partial J(0)$. By Lemma~\ref{lem:HJ},
\[
H(T)\le J(0)=H(T_0)\qquad\forall T\in\R^m .
\]
So the value of \eqref{dual} is $\sup_TH(T)=H(T_0)=J(0)$, which is the value of \eqref{primal}. Let $(\Phi,\Psi)$ be a maximizing pair in \eqref{Kdual} for $T=T_0$ satisfying \eqref{conj}. Then $(\Phi,\Psi,T_0)$ is admissible in \eqref{dual} and
\[
\int_X\Phi\,d\mu+\int_Y\Psi\,d\nu=H(T_0)=J(0),
\]
so it is a maximizer.

Now let $(\Phi,\Psi,T_0)$ be any maximizer of \eqref{dual}, so that $\int\Phi\,d\mu+\int\Psi\,d\nu=J(0)$, and let $\gamma\in\PiW$. Since $\int F\,d\gamma=0$,
\begin{equation}\label{slack}
\int\left(c_{T_0}(x,y)-\Phi(x)-\Psi(y)\right)d\gamma(x,y)=\int c\,d\gamma-J(0).
\end{equation}
The integrand on the left is non-negative. So $\gamma$ is a minimizer of \eqref{primal} if and only if the integrand vanishes $\gamma$-a.e., that is, $\gamma(\G)=1$.
\end{proof}

\begin{remark}\label{rem:any}
(i) By \eqref{slack}, \emph{every} minimizer of \eqref{primal} is concentrated on the \emph{same} set $\G$, and every minimizer of \eqref{primal} is an unconstrained optimal plan for the cost $c_{T_0}$. The converse is not true in general: an optimal plan for $c_{T_0}$ need not belong to $\PiW$.

(ii) If $(\Phi,\Psi)$ satisfies \eqref{conj}, then $\Phi$ and $\Psi$ are infima of continuous functions and hence upper semicontinuous. So $\G=\{\Phi+\Psi-c_{T_0}\ge0\}$ is closed, and $\spt(\gamma)\subset\G$ for every minimizer $\gamma$.

(iii) The last part of the proof only uses that \eqref{dual} is attained and that there is no duality gap. So by Lemma~\ref{lem:HJ} it applies whenever $\PiW\neq\emptyset$ and \eqref{dual} is attained, or equivalently $\partial J(0)\ne\emptyset$, even if Assumption~\ref{ass:nd} fails.
\end{remark}

\section{Uniqueness of the optimal plan}\label{sec:unique}

\subsection{Proof of Theorem~\ref{thm:unique}}

In this section $X$ and $Y$ are compact metric spaces, $c$ is continuous, and $(\Phi,\Psi,T_0)$ is a maximizer of \eqref{dual} satisfying \eqref{conj}. Note that \eqref{growth} holds trivially since $c$ is bounded.

\begin{lemma}\label{lem:contpot}
The functions $\Phi$ and $\Psi$ are real-valued and continuous. The contact set $\G$ is compact, and $\Gamma(x)=\{y\in Y:(x,y)\in\G\}$ is non-empty and compact for every $x\in X$.
\end{lemma}

\begin{proof}
Since $\Psi\in L^1(\nu)$, there is $y_0\in Y$ with $\Psi(y_0)\in\R$, so $\Phi\le c_{T_0}(\cdot,y_0)-\Psi(y_0)$ is bounded above. The second identity in \eqref{conj} then shows that $\Psi$ is bounded below, and likewise $\Psi$ is bounded above and $\Phi$ is bounded below. Since $c_{T_0}$ is uniformly continuous on $X\times Y$, the functions $c_{T_0}(\cdot,y)-\Psi(y)$, $y\in Y$, have a common modulus of continuity, which is inherited by their infimum $\Phi$. The same argument applies to $\Psi$. So $\G$ is closed, hence compact. For $x\in X$ the continuous function $c_{T_0}(x,\cdot)-\Psi$ attains its minimum $\Phi(x)$ on $Y$, and so $\Gamma(x)\neq\emptyset$.
\end{proof}

For $y\in\Gamma(x)$ we have $c_{T_0}(x,y)=\Phi(x)+\Psi(y)$. Therefore the set in \eqref{Rbeta} is
\begin{equation}\label{Rtheta}
R_\beta(x)=\argmax_{y\in\Gamma(x)}\theta(y),\qquad\theta:=\Psi-\beta\in C(Y).
\end{equation}

\begin{lemma}\label{lem:structure}
Let $\G$ be $(c,W)$-extreme with $\beta$, $M$, and $N$ as in Definition~\ref{def:extreme}, and let $\theta$ be as in \eqref{Rtheta}. Then there are Borel sets $D\subset M$ and $E\subset N$ and Borel maps $h:D\to Y$ and $g:E\to M$ such that
\begin{enumerate}[label=(\roman*)]
\item $\G\cap(M\times N)$ is the disjoint union of $\{(x,h(x)):x\in D,\ h(x)\in N\}$ and $\{(g(y),y):y\in E\}$;
\item $\theta(h(g(y)))>\theta(y)$ for every $y\in E$ with $g(y)\in D$.
\end{enumerate}
\end{lemma}

\begin{proof}
Let $D$ be the set of all $x\in M$ for which $R_\beta(x)$ is a singleton, and write $R_\beta(x)=\{h(x)\}$ for $x\in D$. We first check measurability. For a closed set $C\subset Y$ put $v_C(x):=\max\{\theta(y):y\in\Gamma(x)\cap C\}$, with $\max\emptyset=-\infty$. Since $\G\cap(X\times C)$ is compact and $\theta$ is continuous, $v_C$ is upper semicontinuous. So
\[
B_C:=\{x\in X:\ R_\beta(x)\cap C\ne\emptyset\}=\{x\in X:\ v_C(x)=v_Y(x)\}
\]
is a Borel set. Let $(C_i)_{i\in\N}$ be the closures of the elements of a countable base of $Y$. Then $R_\beta(x)$ has at least two elements if and only if $x\in B_{C_i}\cap B_{C_j}$ for some $i,j$ with $C_i\cap C_j=\emptyset$. Hence $D$ is Borel. Since $h^{-1}(C)=D\cap B_C$ for every closed set $C\subset Y$, the map $h$ is Borel.

Let $Q:=\left(\G\cap(M\times N)\right)\setminus\Graph(h)$, which is a Borel set. We claim that for every $y\in N$ there is at most one $x\in M$ with $(x,y)\in Q$. Suppose that $(x_1,y),(x_2,y)\in Q$ with $x_1\neq x_2$. For $i=1,2$ there is $y_i\in R_\beta(x_i)$ with $y_i\ne y$: if $x_i\in D$ we take $y_i=h(x_i)$, which is different from $y$ since $(x_i,y)\notin\Graph(h)$, and if $x_i\notin D$ then $R_\beta(x_i)$ has at least two elements. Then
\[
y\in\left(\Gamma(x_1)\setminus\{y_1\}\right)\cap\left(\Gamma(x_2)\setminus\{y_2\}\right)\cap N,
\]
which contradicts \eqref{extreme}.

So $\Pro_Y$ is injective on $Q$. By the Lusin--Souslin theorem \cite[Corollary 15.2]{Kechris}, $E:=\Pro_Y(Q)$ is a Borel set and the inverse of $\Pro_Y|_Q$ is Borel. Hence $Q=\{(g(y),y):y\in E\}$ with a Borel map $g:E\to M$, which proves (i). If $y\in E$ and $x:=g(y)\in D$, then $y\in\Gamma(x)$ and $y\neq h(x)$. Since $h(x)$ is the unique maximum point of $\theta$ on $\Gamma(x)$, we get $\theta(h(x))>\theta(y)$, which is (ii).
\end{proof}

\begin{proof}[Proof of Theorem~\ref{thm:unique}]
By Theorem~\ref{thm:dual}, the problem \eqref{primal} has a minimizer and every minimizer is concentrated on $\G$. So it suffices to show that there is at most one $\gamma\in\Pimn$ with $\gamma(\G)=1$.

Let $\gamma_1,\gamma_2\in\Pimn$ with $\gamma_1(\G)=\gamma_2(\G)=1$, and put $\sigma:=\gamma_1-\gamma_2$. This is a finite signed measure which is concentrated on $\G\cap(M\times N)$ and whose marginals are both zero. Let $D,E,h,g$ be as in Lemma~\ref{lem:structure}, and let $\sigma=\sigma_h+\sigma_g$, where $\sigma_h$ and $\sigma_g$ are the restrictions of $\sigma$ to $\Graph(h)$ and to $\{(g(y),y):y\in E\}$. Set
\[
\alpha:=(\Pro_X)_\sharp\sigma_h,\qquad\rho:=(\Pro_Y)_\sharp\sigma_g .
\]
Then $\alpha$ is concentrated on $D$, $\rho$ is concentrated on $E$, $\sigma_h=(\id,h)_\sharp\alpha$, and $\sigma_g=(g,\id)_\sharp\rho$. Since the marginals of $\sigma$ vanish,
\begin{equation}\label{margzero}
\alpha+g_\sharp\rho=0\quad\text{on }X,\qquad h_\sharp\alpha+\rho=0\quad\text{on }Y .
\end{equation}
Let $E_D:=g^{-1}(D)\subset E$. As $\alpha$ is concentrated on $D$, the first identity gives $\alpha=-(g_\sharp\rho)|_D=-g_\sharp(\rho|_{E_D})$. Inserting this into the second identity we obtain
\begin{equation}\label{fixedpoint}
\rho=(h\circ g)_\sharp(\rho|_{E_D}),\qquad\text{and hence}\qquad\abs\rho\le(h\circ g)_\sharp(\abs\rho|_{E_D}) .
\end{equation}
Comparing the total masses in the last inequality gives $\abs\rho(Y)\le\abs\rho(E_D)\leq\abs\rho(Y)$. So $\abs\rho$ is concentrated on $E_D$, and the two measures in this inequality have the same finite total mass, which means that they are equal:
\[
\abs\rho=(h\circ g)_\sharp(\abs\rho|_{E_D}).
\]
Integrating the bounded function $\theta$ we get
\[
\int_{E_D}\left[\theta(h(g(y)))-\theta(y)\right]d\abs\rho(y)=0 .
\]
By Lemma~\ref{lem:structure}(ii) the integrand is positive on $E_D$. So $\abs\rho(E_D)=0$, and hence $\rho=0$. By \eqref{margzero} also $\alpha=0$. Thus $\sigma=(\id,h)_\sharp\alpha+(g,\id)_\sharp\rho=0$, that is, $\gamma_1=\gamma_2$.
\end{proof}

\begin{remark}
The proof uses the ideas of Hestir and Williams \cite{HestirWilliams} and of \cite{MoameniRifford}: a set which is the union of a graph and an antigraph carries at most one coupling, provided that $h\circ g$ admits a bounded function $\theta$ which increases strictly along its orbits. We have included a complete argument, since the multiplier $T_0$ and the function $\beta$ enter through $\theta=\Psi-\beta$. By Remark~\ref{rem:any}(iii), Theorem~\ref{thm:unique} and its corollaries remain true if Assumption~\ref{ass:nd} is replaced by $\partial J(0)\ne\emptyset$, in particular in the setting of Section~\ref{sec:boundary}.
\end{remark}

\subsection{The role of the multiplier}

One could try to define extremality by using the maximum points of the original cost $c$ on the sets $\Gamma(x)$, instead of those of $c_{T_0}$. The following example shows that this does not imply uniqueness.

\begin{example}\label{ex:counter}
Let $X=Y=\{1,2,3,4\}$ and let $\mu=\nu$ be the uniform probability measure. Let $B=\{1,2\}^2\cup\{3,4\}^2$ and define a cost and a single constraint ($m=1$) by
\[
c(i,j)=\begin{cases}1&i=j,\\0&(i,j)\in B,\ i\neq j,\\10&(i,j)\notin B,\end{cases}
\qquad
F(i,j)=\begin{cases}c(i,j)-\frac12&(i,j)\in B,\\0&(i,j)\notin B.\end{cases}
\]
The coupling concentrated on the diagonal gives $\int F\,d\gamma=\frac12$, and the coupling which exchanges $1\leftrightarrow2$ and $3\leftrightarrow4$ gives $\int F\,d\gamma=-\frac12$. So Assumption~\ref{ass:nd} holds. For $T_0=-1$ we have
\[
c_{T_0}=c-F=\tfrac12\ \text{ on }B,\qquad c_{T_0}=10\ \text{ off }B .
\]
Hence $(\Phi,\Psi,T_0)=(\frac12,0,-1)$ is admissible in \eqref{dual} with value $\frac12$, it satisfies \eqref{conj}, and its contact set is $\G=B$. For $p\in[0,\frac14]$ let $\gamma^p$ be the coupling concentrated on $B$ with
\[
\gamma^p(1,1)=\gamma^p(2,2)=p,\qquad\gamma^p(3,3)=\gamma^p(4,4)=\tfrac14-p,
\]
the remaining entries on $B$ being determined by the marginals. Then $\int F\,d\gamma^p=\int c\,d\gamma^p-\frac12=0$ and $\int c\,d\gamma^p=\frac12$. So $(\Phi,\Psi,T_0)$ is a maximizer of \eqref{dual}, and \emph{every} $\gamma^p$, $p\in[0,\frac14]$, is a minimizer of \eqref{primal}.

On the other hand, the unique maximum point of $c(i,\cdot)$ on $\Gamma(i)$ is $j=i$. After removing it, the sets $\Gamma(1)\setminus\{1\}=\{2\}$, $\Gamma(2)\setminus\{2\}=\{1\}$, $\Gamma(3)\setminus\{3\}=\{4\}$, and $\Gamma(4)\setminus\{4\}=\{3\}$ are pairwise disjoint. So \eqref{extreme} would hold if $R_\beta(x)$ were replaced by $\argmax_{\Gamma(x)}c(x,\cdot)$. By contrast, $\G$ is not $(c,W)$-extreme in the sense of Definition~\ref{def:extreme}, in accordance with Theorem~\ref{thm:unique}.
\end{example}

\subsection{Proofs of Corollaries~\ref{cor:twist} and~\ref{cor:subtwist}}

Suppose that \ref{R} holds, and let $(\Phi,\Psi,T_0)$ be the maximizer of \eqref{dual} given by Theorem~\ref{thm:dual}. We extend $\Phi$ to $U$ by
\begin{equation}\label{hatphi}
\hat\Phi(z):=\min_{y\in Y}\{c_{T_0}(z,y)-\Psi(y)\},\qquad z\in U .
\end{equation}

\begin{lemma}\label{lem:diff}
The function $\hat\Phi$ is locally Lipschitz on $U$, and $\hat\Phi=\Phi$ on $X$. If $x\in X$ is a point of differentiability of $\hat\Phi$, then
\begin{equation}\label{firstorder}
\nabla\hat\Phi(x)=\nabla_xc_{T_0}(x,y)\qquad\forall y\in\Gamma(x).
\end{equation}
If $\mu$ is absolutely continuous with respect to the Lebesgue measure (the Riemannian volume, if $U$ is a manifold), then the set $M_0$ of all $x\in X$ at which $\hat\Phi$ is differentiable is a Borel set with $\mu(M_0)=1$.
\end{lemma}

\begin{proof}
Since $\nabla_xc_{T_0}$ is continuous on $U\times Y$ and $Y$ is compact, the functions $c_{T_0}(\cdot,y)-\Psi(y)$, $y\in Y$, are Lipschitz on every small closed ball in $U$, with a constant independent of $y$. This property passes to their minimum. The identity $\hat\Phi=\Phi$ on $X$ is \eqref{conj}. If $x\in X$ and $y\in\Gamma(x)$, then the function $z\mapsto c_{T_0}(z,y)-\Psi(y)-\hat\Phi(z)$ is non-negative on the open set $U$ and vanishes at $z=x$. So its gradient at $x$ is zero if $\hat\Phi$ is differentiable at $x$. The last assertion follows from Rademacher's theorem.
\end{proof}

\begin{proof}[Proof of Corollary~\ref{cor:twist}]
Let $x\in M_0$. By \eqref{firstorder} and the twist condition for $c_{T_0}$, the non-empty set $\Gamma(x)$ consists of a single point, which we denote by $S(x)$. For every closed set $C\subset Y$,
\[
S^{-1}(C)=M_0\cap\Pro_X\left(\G\cap(X\times C)\right)
\]
is a Borel set, because $\G\cap(X\times C)$ is compact. So $S:M_0\to Y$ is a Borel map. By Theorem~\ref{thm:dual}, every minimizer $\gamma$ of \eqref{primal} satisfies $\gamma(\G)=1$. So it is concentrated on $\G\cap(M_0\times Y)=\Graph(S)$ and has first marginal $\mu$, that is, $\gamma=(\id,S)_\sharp\mu$. Since $S$ does not depend on $\gamma$, the minimizer is unique.
\end{proof}

\begin{proof}[Proof of Corollary~\ref{cor:subtwist}]
Fix a point $\bar x\in X$ and define
\[
\beta:=c_{T_0}(\bar x,\cdot)\in C(Y),\qquad M:=M_0\setminus\{\bar x\},\qquad N:=Y .
\]
Since $\mu$ is absolutely continuous, $\mu(M)=1$. We show that \eqref{extreme} holds with these choices. Suppose by contradiction that there are $x_1\ne x_2$ in $M$, $y_i\in R_\beta(x_i)$, and
\[
y\in\left(\Gamma(x_1)\setminus\{y_1\}\right)\cap\left(\Gamma(x_2)\setminus\{y_2\}\right).
\]
Consider the $C^1$ function
\[
\delta(x):=\left[c_{T_0}(x,y)-\beta(y)\right]-\left[c_{T_0}(x,y_1)-\beta(y_1)\right],\qquad x\in X ,
\]
which satisfies $\delta(\bar x)=0$ by the choice of $\beta$. Since $y,y_1\in\Gamma(x_1)$, \eqref{firstorder} shows that $x_1$ is a critical point of $\delta$. As $y\ne y_1$, the subtwist condition implies that $x_1$ is either the unique global minimum point or the unique global maximum point of $\delta$.

With $\theta=\Psi-\beta$ we have $\delta(x_1)=\theta(y)-\theta(y_1)\le0$, because $(x_1,y),(x_1,y_1)\in\G$ and $y_1\in R_\beta(x_1)$. Moreover, $c_{T_0}(x_2,y)=\Phi(x_2)+\Psi(y)$ since $y\in\Gamma(x_2)$, and $c_{T_0}(x_2,y_1)\ge\Phi(x_2)+\Psi(y_1)$. So
\[
\delta(x_2)\le\theta(y)-\theta(y_1)=\delta(x_1).
\]
As $x_2\ne x_1$, the point $x_1$ is not the unique global minimum point of $\delta$. Hence it is the unique global maximum point, and since $\bar x\neq x_1$ we get
\[
0=\delta(\bar x)<\delta(x_1)\le0 ,
\]
a contradiction. So $\G$ is $(c,W)$-extreme, and uniqueness follows from Theorem~\ref{thm:unique}.
\end{proof}

\section{Application: quadratic cost with skew-symmetric constraints}\label{sec:applications}

Let $A_1,\dots,A_m\in\R^{N\times N}$ be skew-symmetric matrices, that is, $A_k^t=-A_k$ for $k=1,\dots,m$. Consider the constraint functions and the cost
\begin{equation}\label{skew}
F_k(x,y)=\scal{x}{A_ky},\quad k=1,\dots,m,\qquad c(x,y)=\abs{x-y}^2,\qquad x,y\in\R^N ,
\end{equation}
and the problem
\begin{equation}\label{quadprimal}
\inf_{\gamma\in\PiW}\int\abs{x-y}^2\,d\gamma,\qquad \PiW=\left\{\gamma\in\Pimn:\int\scal{x}{A_ky}\,d\gamma=0,\ k=1,\dots,m\right\}.
\end{equation}
For $T\in\R^m$ put
\[
B_T:=\sum_{k=1}^mt_kA_k,\qquad L_T:=2I-B_T .
\]
The perturbed cost is
\begin{equation}\label{cTquad}
c_T(x,y)=\abs{x-y}^2+\scal{x}{B_Ty}=\abs x^2+\abs y^2-\scal{x}{L_Ty}.
\end{equation}

\begin{lemma}\label{lem:LT}
The matrix $L_T$ is invertible for every $T\in\R^m$.
\end{lemma}
\begin{proof}
If $L_Tz=0$, then $0=\scal{L_Tz}{z}=2\abs z^2-\scal{B_Tz}{z}=2\abs z^2$, since $B_T$ is skew-symmetric. So $z=0$.
\end{proof}

\begin{theorem}\label{thm:quad}
Let $X$ and $Y$ be compact subsets of $\R^N$, let $\mu$ be absolutely continuous with respect to the Lebesgue measure, and suppose that Assumption~\ref{ass:nd} holds for $F=(F_1,\dots,F_m)$ as in \eqref{skew}. Then \eqref{quadprimal} has a unique minimizer $\gamma_0$. Moreover, if $T_0$ is an optimal multiplier, then there is a convex function $\varphi:\R^N\to\R$ such that
\begin{equation}\label{explicit}
\gamma_0=(\id,S)_\sharp\mu,\qquad S(x)=L_{T_0}^{-1}\nabla\varphi(x)\quad\text{for $\mu$-a.e.\ }x .
\end{equation}
\end{theorem}

\begin{proof}
The functions in \eqref{skew} are smooth on $\R^N\times\R^N$, so \ref{R} holds with $U=\R^N$. By \eqref{cTquad}, $\nabla_xc_T(x,y)=2x-L_Ty$, which is injective in $y$ by Lemma~\ref{lem:LT}. So $c_T$ satisfies the twist condition for every $T\in\R^m$, and Corollary~\ref{cor:twist} shows that there is a unique minimizer $\gamma_0$ and that it is concentrated on the graph of a Borel map $S$. By \eqref{hatphi} and \eqref{cTquad}, the function
\[
\varphi(x):=\abs x^2-\hat\Phi(x)=\max_{y\in Y}\left\{\scal{x}{L_{T_0}y}-\abs y^2+\Psi(y)\right\}
\]
is convex and finite on $\R^N$, as a maximum of affine functions. By \eqref{firstorder}, $\nabla\hat\Phi(x)=2x-L_{T_0}S(x)$ for $\mu$-a.e.\ $x$, that is, $\nabla\varphi(x)=L_{T_0}S(x)$.
\end{proof}

When $T_0=0$ we have $L_{T_0}=2I$, and \eqref{explicit} is Brenier's theorem \cite{Brenier}. In general, \eqref{explicit} says that $\gamma_0$ is obtained from the Brenier map between $\mu$ and $(L_{T_0})_\sharp\nu$. Theorem~\ref{thm:quad} applies in particular to the marginals of Examples~\ref{ex:cube} and~\ref{ex:active}. In the latter, the constraint is active and $T_0\neq0$.

On closed manifolds the twist condition fails, but Corollary~\ref{cor:subtwist} applies to spheres. We denote by $\mathbb S^{N-1}$ the unit sphere of $\R^N$.

\begin{theorem}\label{thm:sphere}
Let $N\ge2$, let $X=\mathbb S^{N-1}$, let $Y\subset\R^N$ be compact, and let $\mu$ be absolutely continuous with respect to the surface measure on $\mathbb S^{N-1}$. Suppose that Assumption~\ref{ass:nd} holds for $F=(F_1,\dots,F_m)$ as in \eqref{skew}. Then \eqref{quadprimal} has a unique minimizer.
\end{theorem}

\begin{proof}
Let $T\in\R^m$ and let $y_1\ne y_2$ in $Y$. By \eqref{cTquad}, for $x\in\mathbb S^{N-1}$,
\[
c_T(x,y_1)-c_T(x,y_2)=\abs{y_1}^2-\abs{y_2}^2-\scal{x}{w},\qquad w:=L_T(y_1-y_2),
\]
and $w\neq0$ by Lemma~\ref{lem:LT}. The critical points of $x\mapsto\scal xw$ on $\mathbb S^{N-1}$ are $\pm w/\abs w$, which are its unique global maximum point and its unique global minimum point. So $c_T$ satisfies the subtwist condition for every $T\in\R^m$, and Corollary~\ref{cor:subtwist} applies.
\end{proof}

The following proposition gives a class of marginals for which the non-degeneracy condition holds for any number of constraints.

\begin{proposition}\label{prop:rot}
Let $\mu=\nu\ne\delta_0$ be a compactly supported probability measure on $\R^N$ which is invariant under rotations, and let $A_1,\dots,A_m$ be linearly independent skew-symmetric matrices. Then Assumption~\ref{ass:nd} holds for $F=(F_1,\dots,F_m)$ as in \eqref{skew}.
\end{proposition}

\begin{proof}
Let $\lambda\in\R^m\setminus\{0\}$ and $B:=\sum_k\lambda_kA_k\neq0$. For $t\in\R$ the matrix $e^{-tB}$ is a rotation, so $\gamma_t:=(\id,e^{-tB})_\sharp\mu\in\Pimn$. The function
\[
q(t):=\int\scal\lambda F\,d\gamma_t=\int\scal{x}{Be^{-tB}x}\,d\mu(x)
\]
satisfies $q(0)=0$ and $q'(0)=-\int\scal{x}{B^2x}\,d\mu=\int\abs{Bx}^2\,d\mu$. This is positive: otherwise $\mu$ would be concentrated on the proper subspace $\ker B$, and by rotation invariance on $\bigcap_R R(\ker B)=\{0\}$, where a countable dense set of rotations $R$ suffices. So $q(t)>0$ for small $t>0$.
\end{proof}

\section{The boundary case}\label{sec:boundary}

In this section $X$ and $Y$ are Polish spaces, $c$ is continuous and satisfies \eqref{growth}, and we consider a single constraint ($m=1$) given by a non-negative function $f\in C_b(X\times Y)$. The constrained set is
\[
\KK(\mu,\nu)=\left\{\gamma\in\Pimn:\ \int_{X\times Y}f\,d\gamma=0\right\}.
\]
This is \eqref{PiW} with $m=1$ and $F=f$, that is, $\KK(\mu,\nu)=\PiW$ with $W=\{tf:t\in\R\}$. \textbf{We assume throughout that $\KK(\mu,\nu)\neq\emptyset$}. Since $f\ge0$ is continuous, $\int f\,d\gamma=0$ if and only if $\spt(\gamma)\subset\{f=0\}$. We study the primal problem
\begin{equation}\label{bprimal}
\inf_{\gamma\in\KK(\mu,\nu)}\int_{X\times Y}c\,d\gamma
\end{equation}
and its dual, which is \eqref{dual} with $m=1$, $F=f$, and $T=t$:
\begin{equation}\label{bdual}
\sup_{\Phi,\Psi,t}\left\{\int_X\Phi\,d\mu+\int_Y\Psi\,d\nu:\ \Phi(x)+\Psi(y)-tf(x,y)\le c(x,y)\ \ \forall(x,y)\in X\times Y\right\}.
\end{equation}
The value function \eqref{J} becomes
\[
J(u)=\inf\left\{\int c\,d\gamma:\ \gamma\in\Pimn,\ \int f\,d\gamma=u\right\}.
\]
By Lemma~\ref{lem:cont}, $J$ is convex and proper, $J(0)<\infty$ because $\KK(\mu,\nu)\neq\emptyset$, and
\[
\dom J=\left\{\int f\,d\gamma:\gamma\in\Pimn\right\}=[0,u_{\max}],\qquad u_{\max}:=\max_{\gamma\in\Pimn}\int f\,d\gamma .
\]

\begin{remark}[Assumption~\ref{ass:nd} always fails]
For $\lambda=-1$, condition \eqref{nd} requires $\sup_{\gamma\in\Pimn}\int(-f)\,d\gamma>0$, which is impossible since $f\ge0$. Equivalently, $0$ is a boundary point of $\dom J=[0,u_{\max}]$. So the argument of Section~\ref{sec:dual} based on $0\in\inte(\dom J)$ is not available. The function $J$ is still convex, and the question is whether it has a subgradient at the endpoint $0$.
\end{remark}

\begin{lemma}\label{lem:slope}
\begin{enumerate}[label=(\alph*)]
\item $\partial J(0)\ne\emptyset$ if and only if $J$ has finite slope at $0$, that is,
\begin{equation}\label{slope}
\exists L\ge0:\quad J(u)\ge J(0)-Lu\quad\text{for all }u\ge0 .
\end{equation}
\item If \eqref{slope} holds with $L=t_0$, then \eqref{bdual} is attained at a triple $(\Phi_{t_0},\Psi_{t_0},t_0)$.
\end{enumerate}
\end{lemma}

\begin{proof}
(a) Recall that $s\in\partial J(0)$ means $J(u)\ge J(0)+su$ for all $u\in\R$. Since $J(u)=+\infty$ for $u<0$, we only need to consider $u\ge0$. If $s\in\partial J(0)$, then \eqref{slope} holds with $L=\max\{-s,0\}$. Conversely, if \eqref{slope} holds, then $-L\in\partial J(0)$.

(b) We have $-t_0\in\partial J(0)$, and so $H(t_0)=J(0)$ by Lemma~\ref{lem:HJ}. By \eqref{Kdual} there exist $\Phi_{t_0}\in L^1(\mu)$ and $\Psi_{t_0}\in L^1(\nu)$ such that $\Phi_{t_0}(x)+\Psi_{t_0}(y)\le c(x,y)+t_0f(x,y)$ for all $(x,y)$ and
\[
\int\Phi_{t_0}\,d\mu+\int\Psi_{t_0}\,d\nu=H(t_0)=J(0).
\]
So $(\Phi_{t_0},\Psi_{t_0},t_0)$ is admissible in \eqref{bdual}. On the other hand, for every admissible $(\Phi,\Psi,t)$ and every $\gamma\in\KK(\mu,\nu)$,
\[
\int\Phi\,d\mu+\int\Psi\,d\nu=\int(\Phi(x)+\Psi(y))\,d\gamma\le\int(c+tf)\,d\gamma=\int c\,d\gamma .
\]
Taking the infimum over $\gamma\in\KK(\mu,\nu)$ we see that the value of \eqref{bdual} is at most $J(0)$. Hence $(\Phi_{t_0},\Psi_{t_0},t_0)$ is a maximizer.
\end{proof}

\subsection{A linear error bound}

Fix a metric $d$ on $X\times Y$ compatible with its topology, and let
\[
W_d(\gamma,\gamma')=\inf\left\{\int d(z,z')\,d\pi(z,z'):\ \pi\in\Pi(\gamma,\gamma')\right\}\in[0,\infty]
\]
be the associated Kantorovich--Rubinstein distance on $\PP(X\times Y)$. For a set $\mathcal A\subset\PP(X\times Y)$ we put $W_d(\gamma,\mathcal A)=\inf_{\gamma'\in\mathcal A}W_d(\gamma,\gamma')$. The replacement for Assumption~\ref{ass:nd} reads as follows.

\begin{assumption}[Linear error bound]\label{ass:eb}
There exists $\kappa>0$ such that
\begin{equation}\label{eb}
W_d(\gamma,\KK(\mu,\nu))\le\kappa\int f\,d\gamma\qquad\text{for all }\gamma\in\Pimn .
\end{equation}
\end{assumption}

This condition says that a coupling that violates the constraint by the amount $\int f\,d\gamma$ can be moved into $\KK(\mu,\nu)$ at a transport cost proportional to that amount. Note that Assumption~\ref{ass:eb} only involves $f$, $\mu$, and $\nu$, and not the cost $c$. It is an analogue of Hoffman's error bound for linear systems \cite{Hoffman}, and the way in which it is used below is an instance of the exact penalization principle \cite[Proposition 2.4.3]{Clarke}: a Lipschitz functional can be minimized over a constraint set by adding a sufficiently large multiple of a function which controls the distance to that set.

\begin{remark}
The constant $\kappa$ can be absorbed into $f$. Indeed, replacing $f$ by $\kappa f$ leaves $\KK(\mu,\nu)$ and the primal problem unchanged, and turns \eqref{eb} into the same condition with $\kappa=1$.
\end{remark}

\begin{example}\label{ex:diag}
Let $X=Y$ be a compact metric space with metric $\rho$, let $\mu=\nu$, and equip $X\times X$ with $d((x,y),(x',y'))=\rho(x,x')+\rho(y,y')$. Take $f(x,y)=\rho(x,y)$. We claim that $\KK(\mu,\mu)=\{\gamma_{\id}\}$, where $\gamma_{\id}:=(\id,\id)_\sharp\mu$, and that Assumption~\ref{ass:eb} holds with $\kappa=1$.

Since $\rho(x,y)=0$ if and only if $x=y$, the zero set $\{f=0\}$ is the diagonal $\Delta=\{(x,x):x\in X\}$, which is closed. Both marginals of $\gamma_{\id}$ are $\mu$, and $\int f\,d\gamma_{\id}=\int\rho(x,x)\,d\mu(x)=0$. Thus $\gamma_{\id}\in\KK(\mu,\mu)$. Conversely, let $\gamma\in\KK(\mu,\mu)$. Since $f\ge0$ and $\int f\,d\gamma=0$, we have $\gamma(\Delta)=1$. For Borel sets $A,B\subset X$ this gives
\[
\gamma(A\times B)=\gamma((A\times B)\cap\Delta)=\gamma(((A\cap B)\times X)\cap\Delta)=\gamma((A\cap B)\times X)=\mu(A\cap B)=\gamma_{\id}(A\times B).
\]
So $\gamma$ and $\gamma_{\id}$ agree on measurable rectangles, which form a $\pi$-system generating the Borel $\sigma$-algebra of $X\times X$, and hence $\gamma=\gamma_{\id}$.

Now fix $\gamma\in\Pi(\mu,\mu)$ and define the continuous map
\[
Q:X\times X\to(X\times X)\times(X\times X),\qquad Q(x,y):=((x,y),(x,x)),
\]
and $\pi:=Q_\sharp\gamma$. The first marginal of $\pi$ is $\gamma$, and the second marginal is $(\id,\id)_\sharp((\Pro_X)_\sharp\gamma)=(\id,\id)_\sharp\mu=\gamma_{\id}$. Thus $\pi\in\Pi(\gamma,\gamma_{\id})$, and
\[
W_d(\gamma,\KK(\mu,\mu))=W_d(\gamma,\gamma_{\id})\le\int d((x,y),(x,x))\,d\gamma(x,y)=\int\rho(x,y)\,d\gamma=\int f\,d\gamma .
\]
Hence \eqref{eb} holds with $\kappa=1$.
\end{example}

Our main result in the boundary case is the following.

\begin{theorem}[Dual attainment in the boundary case]\label{thm:boundary}
Suppose that Assumption~\ref{ass:eb} holds and that $c$ is Lipschitz with respect to $d$. Then the dual problem \eqref{bdual} is attained at a triple $(\Phi_{t_0},\Psi_{t_0},t_0)$ with $t_0=\kappa\Lip(c)$.
\end{theorem}

\begin{proof}
Let $\gamma\in\Pimn$ and put $u=\int f\,d\gamma\ge0$. Fix $\varepsilon>0$. By \eqref{eb} there exist $\gamma'\in\KK(\mu,\nu)$ and $\pi\in\Pi(\gamma,\gamma')$ with $\int d\,d\pi\le\kappa u+\varepsilon$. Then
\[
\int c\,d\gamma'-\int c\,d\gamma=\int(c(z')-c(z))\,d\pi(z,z')\le\Lip(c)\int d(z,z')\,d\pi(z,z')\le\Lip(c)(\kappa u+\varepsilon).
\]
Since $\gamma'\in\KK(\mu,\nu)$,
\[
J(0)\le\int c\,d\gamma+\Lip(c)(\kappa u+\varepsilon).
\]
Taking the infimum over all $\gamma\in\Pimn$ with $\int f\,d\gamma=u$ and letting $\varepsilon\to0$ yields
\[
J(u)\ge J(0)-t_0u\quad\text{for all }u\ge0,\qquad t_0:=\kappa\Lip(c).
\]
So the claim follows from Lemma~\ref{lem:slope}(b).
\end{proof}

For instance, in Example~\ref{ex:diag} the dual problem is attained with $t_0=\Lip(c)$ for every cost $c$ which is Lipschitz with respect to $\rho(x,x')+\rho(y,y')$.

For bounded costs, the Lipschitz assumption can be dropped if the distance $W_d$ is replaced by the total variation distance $\norm{\gamma-\gamma'}_{TV}=\abs{\gamma-\gamma'}(X\times Y)$.

\begin{corollary}[Bounded costs]\label{cor:tv}
Suppose that $c\in C_b(X\times Y)$ and that there exists $\kappa>0$ such that
\begin{equation}\label{tveb}
\inf_{\gamma'\in\KK(\mu,\nu)}\norm{\gamma-\gamma'}_{TV}\le\kappa\int f\,d\gamma\qquad\text{for all }\gamma\in\Pimn .
\end{equation}
Then the dual problem \eqref{bdual} is attained at a triple $(\Phi_{t_0},\Psi_{t_0},t_0)$ with $t_0=\frac12\kappa\osc(c)$, where $\osc(c)=\sup c-\inf c$.
\end{corollary}

\begin{proof}
Let $m_c=\frac12(\sup c+\inf c)$, so that $\abs{c-m_c}\le\frac12\osc(c)$. Let $\gamma\in\Pimn$, $u=\int f\,d\gamma$, and $\varepsilon>0$. By \eqref{tveb} there exists $\gamma'\in\KK(\mu,\nu)$ with $\norm{\gamma-\gamma'}_{TV}\le\kappa u+\varepsilon$. Since $\gamma-\gamma'$ has total mass zero,
\[
\int c\,d(\gamma'-\gamma)=\int(c-m_c)\,d(\gamma'-\gamma)\le\frac12\osc(c)\norm{\gamma-\gamma'}_{TV}\le\frac12\osc(c)(\kappa u+\varepsilon).
\]
The rest of the argument is identical to the proof of Theorem~\ref{thm:boundary}.
\end{proof}

\begin{remark}
Condition \eqref{tveb} is much more restrictive than \eqref{eb} when the marginals have no atoms. For example, let $X=Y=\R/\mathbb Z$ with its usual distance $\rho$, let $\mu=\nu$ be the Lebesgue measure, and let $f=\rho$. By Example~\ref{ex:diag}, \eqref{eb} holds with $\kappa=1$. For $0<\varepsilon<\frac12$ and $\gamma_\varepsilon:=(\id,\id+\varepsilon)_\sharp\mu$, however, $\int f\,d\gamma_\varepsilon=\varepsilon$, while $\gamma_\varepsilon$ and $\gamma_{\id}$ are mutually singular, so $\norm{\gamma_\varepsilon-\gamma_{\id}}_{TV}=2$. Hence \eqref{tveb} fails for every $\kappa$. The main application of Corollary~\ref{cor:tv} is to finitely supported marginals.
\end{remark}

\subsection{A constraint built from Kantorovich potentials}\label{sec:slack}

Let $\norm\cdot$ be an arbitrary norm on $\R^N$. No smoothness or strict convexity is assumed. This section examines a natural one-signed constraint: the slack in the dual constraint of the $W_1$ problem for the metric $\norm{x-y}$. For this constraint, the constrained set is the set of optimal plans for the cost $\norm{x-y}$, so that \eqref{bprimal} is the problem of selecting, among these plans, one that minimizes a second cost $c$. When the marginals are finitely supported, we show that Assumption~\ref{ass:eb} and its total variation version \eqref{tveb} hold with explicit constants, which yields an explicit multiplier for every cost.

Let $\mu,\nu$ be compactly supported Borel probability measures on $\R^N$, and put $X=\spt\mu$, $Y=\spt\nu$. Equip $X\times Y$ with $d((x,y),(x',y'))=\norm{x-x'}+\norm{y-y'}$. Let $W_1$ denote the Kantorovich--Rubinstein distance with respect to $\norm\cdot$. By Kantorovich--Rubinstein duality, which holds for every metric (see, e.g., \cite[Remark 6.5]{Villani}),
\[
W_1(\mu,\nu)=\min_{\gamma\in\Pimn}\int\norm{x-y}\,d\gamma=\int\phi\,d\mu+\int\psi\,d\nu,
\]
where $\phi=\xi$, $\psi=-\xi$ for a function $\xi:\R^N\to\R$ which is $1$-Lipschitz with respect to $\norm\cdot$, that is, $\abs{\xi(x)-\xi(y)}\le\norm{x-y}$. We call $\xi$ an \emph{optimal potential}. In particular, $\phi(x)+\psi(y)\le\norm{x-y}$. Set
\begin{equation}\label{fslack}
f(x,y):=\norm{x-y}-\phi(x)-\psi(y).
\end{equation}
Then $f\ge0$, and $f$ is continuous and bounded on $X\times Y$. Let $\OO\subset\Pimn$ denote the set of optimal plans for the cost $\norm{x-y}$.

\begin{lemma}\label{lem:slack}
For every $\gamma\in\Pimn$,
\begin{equation}\label{slackid}
\int f\,d\gamma=\int\norm{x-y}\,d\gamma-W_1(\mu,\nu).
\end{equation}
In particular, $\int f\,d\gamma$ does not depend on the choice of the potentials, and $\KK(\mu,\nu)=\OO\neq\emptyset$.
\end{lemma}

\begin{proof}
Since $\gamma$ has marginals $\mu$ and $\nu$, $\int(\phi(x)+\psi(y))\,d\gamma=\int\phi\,d\mu+\int\psi\,d\nu=W_1(\mu,\nu)$, which gives \eqref{slackid}. So $\int f\,d\gamma=0$ if and only if $\int\norm{x-y}\,d\gamma=W_1(\mu,\nu)$, that is, $\gamma\in\OO$.
\end{proof}

From now on, $\mu$ and $\nu$ are finitely supported, that is,
\[
\mu=\sum_{i=1}^pa_i\delta_{x_i},\qquad\nu=\sum_{j=1}^qb_j\delta_{y_j},\qquad a_i,b_j>0,
\]
so that $X=\{x_1,\dots,x_p\}$ and $Y=\{y_1,\dots,y_q\}$. By Lemma~\ref{lem:slack}, Assumption~\ref{ass:eb} reads
\begin{equation}\label{ebdisc}
W_d(\gamma,\OO)\le\kappa\left(\int\norm{x-y}\,d\gamma-W_1(\mu,\nu)\right)\qquad\forall\gamma\in\Pimn .
\end{equation}

\begin{proposition}\label{prop:poly}
Let $V$ be the (finite) set of extreme points of $\Pimn$, and assume that $V\not\subset\OO$. Then \eqref{ebdisc} holds with $\kappa=D/\delta$, where
\[
D:=\max_{z,z'\in X\times Y}d(z,z'),\qquad\delta:=\min\left\{\int\norm{x-y}\,dv-W_1(\mu,\nu):\ v\in V\setminus\OO\right\}>0 .
\]
Moreover, for every $\gamma\in\Pimn$ there exists $\gamma'\in\OO$ with
\begin{equation}\label{tvdisc}
\norm{\gamma-\gamma'}_{TV}\le\frac2\delta\left(\int\norm{x-y}\,d\gamma-W_1(\mu,\nu)\right).
\end{equation}
If $V\subset\OO$, then $\OO=\Pimn$, and \eqref{ebdisc} and \eqref{tvdisc} hold trivially.
\end{proposition}

\begin{proof}
\emph{Step 1: reduction to a polytope.} A measure $\gamma$ on $X\times Y$ is determined by the matrix $G_{ij}=\gamma(\{(x_i,y_j)\})$, and $\gamma\in\Pimn$ means that
\[
G_{ij}\ge0,\qquad\sum_jG_{ij}=a_i,\qquad\sum_iG_{ij}=b_j .
\]
So $\Pimn$ is identified with a set in $\R^{p\times q}$ defined by finitely many linear equalities and inequalities. It is bounded, since $0\le G_{ij}\le1$, and non-empty, since it contains $\mu\otimes\nu$. Hence it is a polytope and it is the convex hull of its finite set $V$ of extreme points \cite[Theorem 19.1 and Corollary 18.5.1]{Rockafellar}.

\emph{Step 2: the constant $\delta$.} Write $\ell(\gamma)=\int\norm{x-y}\,d\gamma=\sum_{i,j}\norm{x_i-y_j}G_{ij}$, which is linear in $\gamma$, so that $W_1(\mu,\nu)=\min_{\Pimn}\ell$ and $\OO=\{\gamma\in\Pimn:\ell(\gamma)=W_1(\mu,\nu)\}$ is convex. Split $V=V_0\cup V_+$, where $V_0:=V\cap\OO$ and $V_+:=V\setminus\OO$. If $V_+=\emptyset$, then $\OO=\Pimn$ by convexity and there is nothing to prove. We assume that $V_+\ne\emptyset$ from now on. Every $v\in V_+$ satisfies $\ell(v)>W_1(\mu,\nu)$, and $V_+$ is finite, so $\delta>0$.

\emph{Step 3: decomposition of a plan.} Let $\gamma\in\Pimn$. By Step 1, $\gamma=\sum_{v\in V}t_vv$ with $t_v\ge0$ and $\sum_vt_v=1$. Put $\tau:=\sum_{v\in V_+}t_v\in[0,1]$. By linearity of $\ell$ and since $\ell(v)=W_1(\mu,\nu)$ for $v\in V_0$,
\begin{equation}\label{tau}
\ell(\gamma)-W_1(\mu,\nu)=\sum_{v\in V_+}t_v(\ell(v)-W_1(\mu,\nu))\ge\delta\tau .
\end{equation}

\emph{Step 4: an optimal plan close to $\gamma$.} We show that there exists $\gamma'\in\OO$ with
\begin{equation}\label{close}
W_d(\gamma,\gamma')\le\tau D\qquad\text{and}\qquad\norm{\gamma-\gamma'}_{TV}\le2\tau .
\end{equation}
Set $Z=X\times Y$. We distinguish three cases.

\emph{Case 1: $\tau=0$.} Then $\gamma=\sum_{v\in V_0}t_vv\in\OO$ by convexity of $\OO$, and \eqref{close} holds with $\gamma'=\gamma$.

\emph{Case 2: $0<\tau<1$.} Define
\[
\gamma':=\frac1{1-\tau}\sum_{v\in V_0}t_vv\in\OO,\qquad\eta:=\frac1\tau\sum_{v\in V_+}t_vv\in\Pimn .
\]
Then $\gamma=(1-\tau)\gamma'+\tau\eta$, so $\gamma-\gamma'=\tau(\eta-\gamma')$ and $\norm{\gamma-\gamma'}_{TV}\le2\tau$. Let $\iota:Z\to Z\times Z$, $\iota(z)=(z,z)$, be the diagonal embedding, and consider
\[
\pi:=(1-\tau)\iota_\sharp\gamma'+\tau(\eta\otimes\gamma')\in\PP(Z\times Z).
\]
For $A\subset Z$ we have $\pi(A\times Z)=(1-\tau)\gamma'(A)+\tau\eta(A)=\gamma(A)$ and $\pi(Z\times A)=(1-\tau)\gamma'(A)+\tau\gamma'(A)=\gamma'(A)$. Hence $\pi\in\Pi(\gamma,\gamma')$. Since $d=0$ on the diagonal,
\[
W_d(\gamma,\gamma')\le\int d(z,z')\,d\pi(z,z')=\tau\iint d(z,z')\,d\eta(z)\,d\gamma'(z')\le\tau D .
\]

\emph{Case 3: $\tau=1$.} Pick any $\gamma'\in\OO$. Since $\gamma\otimes\gamma'\in\Pi(\gamma,\gamma')$, we get $W_d(\gamma,\gamma')\le D=\tau D$ and $\norm{\gamma-\gamma'}_{TV}\le2=2\tau$.

\emph{Step 5: conclusion.} Combining \eqref{close} with \eqref{tau},
\[
W_d(\gamma,\OO)\le\tau D\le\frac D\delta\left(\int\norm{x-y}\,d\gamma-W_1(\mu,\nu)\right),
\]
which is \eqref{ebdisc} with $\kappa=D/\delta$. In the same way, $\norm{\gamma-\gamma'}_{TV}\le2\tau\le\frac2\delta(\ell(\gamma)-W_1(\mu,\nu))$, which is \eqref{tvdisc}.
\end{proof}

\begin{corollary}\label{cor:discrete}
Let $\mu=\sum_{i=1}^pa_i\delta_{x_i}$ and $\nu=\sum_{j=1}^qb_j\delta_{y_j}$ be finitely supported probability measures on $\R^N$, let $f$ be the constraint function defined in \eqref{fslack}, and let $V$, $\OO$, and $\delta$ be as in Proposition~\ref{prop:poly}, with $\delta:=+\infty$ if $V\subset\OO$. Then for every cost $c:X\times Y\to\R$ the dual problem \eqref{bdual} is attained at a triple $(\Phi_{t_0},\Psi_{t_0},t_0)$ with
\[
t_0=\frac{\osc(c)}{\delta}\qquad(t_0=0\text{ if }\delta=+\infty).
\]
\end{corollary}

\begin{proof}
Since $X\times Y$ is finite, $c\in C_b(X\times Y)$. If $V\subset\OO$, then $\OO=\Pimn$ by Proposition~\ref{prop:poly}, so $\int f\,d\gamma=0$ for all $\gamma\in\Pimn$ by Lemma~\ref{lem:slack}. Then $\dom J=\{0\}$, \eqref{slope} holds with $L=0$, and Lemma~\ref{lem:slope}(b) gives the claim with $t_0=0$. Otherwise, by Lemma~\ref{lem:slack} and \eqref{tvdisc}, condition \eqref{tveb} holds with $\kappa=2/\delta$. Thus Corollary~\ref{cor:tv} gives dual attainment with $t_0=\frac12\cdot\frac2\delta\osc(c)=\frac{\osc(c)}\delta$.
\end{proof}

\begin{remark}
For finitely supported marginals, \eqref{bprimal} and \eqref{bdual} are finite-dimensional linear programs, and so the mere attainment of the dual problem also follows from linear programming duality. The point of Corollary~\ref{cor:discrete} is the explicit multiplier $t_0$, which depends on the cost only through $\osc(c)$.
\end{remark}

\begin{remark}
The constants $\delta$ and $D$ depend on the norm. The proofs of this section only use that $\norm{x-y}$ is continuous and that optimal potentials exist. So $\norm{x-y}$ can be replaced by any continuous cost $c_0(x,y)$ on $X\times Y$, with $W_1(\mu,\nu)$ replaced by the optimal value for $c_0$ and $f=c_0-\phi-\psi$, where $(\phi,\psi)$ is a pair of continuous optimal potentials for $c_0$.
\end{remark}

\subsection{Application to the Monge problem}\label{sec:monge}

We now use the constraint of Section~\ref{sec:slack} to study the Monge problem for the cost $\norm{x-y}$,
\begin{equation}\label{monge}
\inf\left\{\int\norm{x-S(x)}\,d\mu(x):\ S:X\to Y\text{ Borel},\ S_\sharp\mu=\nu\right\}.
\end{equation}
If a plan $\gamma\in\OO$ is concentrated on the graph of a Borel map $S$, then $S$ solves \eqref{monge}. The set $\OO$ contains in general many plans which are not concentrated on graphs, and the idea is to select a good one by minimizing a second cost $c$ over $\OO=\KK(\mu,\nu)$. The existence of solutions of \eqref{monge} for $\mu$ absolutely continuous is known; see Sudakov \cite{Sudakov}, Evans and Gangbo \cite{EvansGangbo}, Trudinger and Wang \cite{TrudingerWang}, Caffarelli, Feldman, and McCann \cite{CFM}, and Ambrosio and Pratelli \cite{AmbrosioPratelli} for the Euclidean norm and for more general norms with regularity and convexity properties, Ambrosio, Kirchheim, and Pratelli \cite{AKP} for crystalline norms, and Champion and De Pascale \cite{ChampionDePascale} for general norms. Our aim is to show what can be obtained from dual attainment in the boundary case. There are two choices to be made: the cost $c$, and the function which describes the constraint set $\OO$.

Throughout this subsection, $\mu$ and $\nu$ are compactly supported probability measures on $\R^N$, $X=\spt\mu$, $Y=\spt\nu$, and $f$ is given by \eqref{fslack}. We write $\abs\cdot$ for the Euclidean norm.

\subsubsection{Strictly convex secondary costs}

\begin{theorem}\label{thm:mongemult}
Let $\norm\cdot$ be an arbitrary norm on $\R^N$, let $\mu$ be absolutely continuous with respect to the Lebesgue measure, and let $c(x,y)=\zeta(x-y)$, where $\zeta:\R^N\to\R$ is strictly convex. Suppose that \eqref{bdual} is attained for this cost and the constraint function $f$; this is the case, in particular, if Assumption~\ref{ass:eb} holds. Then the cost $c$ has a unique minimizer over $\OO$. It is of the form $(\id,S)_\sharp\mu$ with a Borel map $S$, and $S$ solves the Monge problem \eqref{monge}.
\end{theorem}

\begin{proof}
The function $\zeta$ is locally Lipschitz, so $c$ is Lipschitz on $X\times Y$, and under Assumption~\ref{ass:eb} the dual is attained by Theorem~\ref{thm:boundary}. In general, let $t$ be an optimal multiplier. Then $-t\in\partial J(0)$ by Lemma~\ref{lem:HJ}, and since $J(u)=+\infty$ for $u<0$ also $-t_0\in\partial J(0)$ for $t_0:=\max\{t,0\}$. By Lemma~\ref{lem:slope}(b), the dual is attained at a triple with multiplier $t_0\ge0$. Since $f(x,y)=\norm{x-y}-\phi(x)-\psi(y)$, we can absorb $t_0\phi$ and $t_0\psi$ into the potentials. So there are $\Phi$ and $\Psi$, which may be taken to be conjugate and hence continuous by Lemma~\ref{lem:contpot}, such that
\begin{equation}\label{theta}
\Phi(x)+\Psi(y)\le\Theta(x-y)\quad\text{on }X\times Y,\qquad\Theta(z):=\zeta(z)+t_0\norm z ,
\end{equation}
with equality on a compact set $\G$ such that $\gamma(\G)=1$ for every minimizer $\gamma$ of $c$ over $\OO$; see Remark~\ref{rem:any}. We extend $\Phi$ to $\R^N$ by $\Phi(x):=\min_{y\in Y}\{\Theta(x-y)-\Psi(y)\}$. As $\Theta$ is locally Lipschitz, so is $\Phi$, and by Rademacher's theorem $\Phi$ is differentiable at $\mu$-a.e.\ $x$.

Let $x\in X$ be such a point and let $(x,y)\in\G$. The function $w\mapsto\Theta(x+w-y)-\Phi(x+w)$ has a minimum at $w=0$. So $\Theta(x-y+w)\ge\Theta(x-y)+\scal{\nabla\Phi(x)}{w}+o(\abs w)$ as $w\to0$, and since $\Theta$ is convex this means that
\[
\nabla\Phi(x)\in\partial\Theta(x-y).
\]
The function $\Theta$ is strictly convex, because $\zeta$ is strictly convex and $t_0\norm\cdot$ is convex. So there is at most one $z\in\R^N$ with $\nabla\Phi(x)\in\partial\Theta(z)$. Hence $y=x-z$ is uniquely determined by $x$, and we write $y=S(x)$. As in the proof of Corollary~\ref{cor:twist}, $S$ is a Borel map and every minimizer of $c$ over $\OO$ is equal to $(\id,S)_\sharp\mu$. Since this plan belongs to $\OO$, the map $S$ solves \eqref{monge}.
\end{proof}

\begin{remark}[Other secondary costs]
On $\{f=0\}$ we have $\norm{x-y}=\phi(x)+\psi(y)$, and therefore
\[
\psi(y)\norm{x-y}=\tfrac12\norm{x-y}^2+\tfrac12\psi(y)^2-\tfrac12\phi(x)^2 .
\]
The last two terms have the same integral for all couplings of $\mu$ and $\nu$. So the costs $\psi(y)\norm{x-y}$ and $\frac12\norm{x-y}^2$ have the same minimizers over $\OO$. More generally, two costs which coincide on $\{f=0\}$ up to a sum of a function of $x$ and a function of $y$ have the same minimizers over $\OO$, but their dual problems \eqref{bdual} need not both be attained.
\end{remark}

Without assuming attainment, one still obtains almost optimal maps, and attainment means that these maps stop depending on the parameter.

\begin{proposition}\label{prop:approx}
Let $\norm\cdot$ be an arbitrary norm, let $\mu$ be absolutely continuous, and let $c(x,y)=\abs{x-y}^2$. For $t\ge0$ the unconstrained transport problem with cost $\abs{x-y}^2+t\norm{x-y}$ has a unique optimal plan $\gamma_t=(\id,S_t)_\sharp\mu$, and
\begin{enumerate}[label=(\roman*)]
\item for $t>0$, $\displaystyle\int\norm{x-S_t(x)}\,d\mu\le W_1(\mu,\nu)+\frac1t\min_{\gamma\in\OO}\int\abs{x-y}^2\,d\gamma$;
\item every weak limit point of $\gamma_t$ as $t\to\infty$ is a minimizer of $c$ over $\OO$;
\item the dual problem \eqref{bdual} for $c$ and $f$ is attained if and only if $S_{t_0}$ solves \eqref{monge} for some $t_0\ge0$, and in this case $S_t=S_{t_0}$ $\mu$-a.e.\ for all $t\ge t_0$.
\end{enumerate}
\end{proposition}

\begin{proof}
The cost $\Theta(x-y)$ with $\Theta(z)=\abs z^2+t\norm z$ is continuous and $\Theta$ is strictly convex, so existence and uniqueness of $\gamma_t$, and the fact that it is given by a map, follow from Kantorovich duality and the proof of Theorem~\ref{thm:mongemult}; see also \cite{GangboMcCann}. Since $\norm{x-y}$ and $f$ differ by $\phi(x)+\psi(y)$, the plan $\gamma_t$ is also the unique optimal plan for $c+tf$, so that, with $H$ as in \eqref{H},
\begin{equation}\label{gammat}
\int c\,d\gamma_t+t\int f\,d\gamma_t=H(t)\le J(0)=\min_{\gamma\in\OO}\int c\,d\gamma .
\end{equation}
As $c\ge0$, we get $\int f\,d\gamma_t\le J(0)/t$, which is (i) by \eqref{slackid}. If $\gamma_{t_k}\rightharpoonup\gamma$ with $t_k\to\infty$, then $\int f\,d\gamma=0$ and $\int c\,d\gamma\le J(0)$ by \eqref{gammat}, which proves (ii).

(iii) If $S_{t_0}$ solves \eqref{monge}, then $\gamma_{t_0}\in\OO$, so $H(t_0)=\int c\,d\gamma_{t_0}\ge J(0)$. Hence $H(t_0)=J(0)$, and the dual is attained by Lemmas~\ref{lem:HJ} and~\ref{lem:slope}. Conversely, suppose that the dual is attained. By Lemma~\ref{lem:HJ} and as in the proof of Theorem~\ref{thm:mongemult}, $-t_0\in\partial J(0)$ for some $t_0\ge0$, and then $-t\in\partial J(0)$ for all $t\ge t_0$ since $\dom J\subset[0,\infty)$. So $H(t)=J(0)$ for $t\ge t_0$, and any minimizer $\gamma\in\OO$ of $c$ over $\OO$ satisfies $\int(c+tf)\,d\gamma=J(0)=H(t)$. By uniqueness $\gamma=\gamma_t$ for all $t\ge t_0$.
\end{proof}

\subsubsection{The choice of the constraint function}

The primal problem depends on the constraint function only through its zero set, but dual attainment does not. If $g\in C(X\times Y)$ satisfies $g\ge0$ and $\{g=0\}=\{f=0\}$, then the set of couplings with $\int g\,d\gamma=0$ is again $\OO$, and all results of this section up to Corollary~\ref{cor:tv} can be applied with $g$ in place of $f$. For the Euclidean norm the natural choice is $g=\sqrt f$. Indeed, $f$ is quadratic in the distance of $y$ from the transport ray through $x$, while the variation of the cost is linear in this distance. The following example shows that this makes a difference, and that attainment also depends on the norm.

\begin{example}\label{ex:shear}
Let $N=2$, let $\mu$ be the Lebesgue measure on $(0,1)^2$, let $\nu=S_\sharp\mu$ with
\[
S(x_1,x_2)=(x_1+2+x_2,\,x_2),
\]
and let $c(x,y)=\abs{x-y}^2$. Let $\norm\cdot$ be the Euclidean norm or the norm $\norm z_1=\abs{z_1}+\abs{z_2}$. In both cases $\xi(x)=-x_1$ is $1$-Lipschitz and $\xi(x)-\xi(S(x))=2+x_2=\norm{x-S(x)}$. So $(\id,S)_\sharp\mu\in\OO$, $\xi$ is an optimal potential, and $f(x,y)=\norm{x-y}-(y_1-x_1)$ vanishes if and only if $x_2=y_2$ and $y_1\ge x_1$. Hence plans in $\OO$ move mass along horizontal lines only. Define
\[
\Phi(x)=-2(2+x_2)x_1,\qquad\Psi(y)=2(2+y_2)y_1-(2+y_2)^2 .
\]
Put $a=y_1-x_1$. Then $(\alpha-a)^2\ge0$ with $\alpha=2+y_2$ gives, for $x\in X$ and $y\in Y$,
\begin{equation}\label{shearineq}
\Phi(x)+\Psi(y)=2\alpha a-\alpha^2+2(y_2-x_2)x_1\le a^2+2\abs{x_2-y_2}\le\abs{x-y}^2+2\abs{x_2-y_2},
\end{equation}
and there is equality everywhere if $y=S(x)$.

\emph{The norm $\norm\cdot_1$.} Here $f(x,y)=\abs{x_2-y_2}$ on $X\times Y$. By \eqref{shearineq}, $(\Phi,\Psi,2)$ is admissible in \eqref{bdual} and its value is $\int c\,d(\id,S)_\sharp\mu$. So the dual problem for $f$ is attained with $t_0=2$.

\emph{The Euclidean norm.} We claim that the dual problem for $f$ is \emph{not} attained. Otherwise, let $t_0\geq0$ and $\Phi_0$ be the multiplier and the first potential in \eqref{theta}. By \eqref{shearineq} and since $x_2=y_2$ on $\{f=0\}$, the plan $(\id,S)_\sharp\mu$ minimizes $c$ over $\OO$. So, as in the proof of Theorem~\ref{thm:mongemult},
\[
\nabla\Phi_0(x)=\left(2\abs{x-S(x)}+t_0\right)\frac{x-S(x)}{\abs{x-S(x)}}=-\left(4+2x_2+t_0,\,0\right)\qquad\text{for a.e. }x\in(0,1)^2 .
\]
Since $\Phi_0$ is Lipschitz and $\partial_2\Phi_0=0$ a.e., $\Phi_0$ depends only on $x_1$, while $\partial_1\Phi_0$ depends on $x_2$. This is a contradiction. In particular, Assumption~\ref{ass:eb} fails for $f$ by Theorem~\ref{thm:boundary}.

On the other hand, with $b=x_2-y_2$ we have $\abs b\le1$, $0<a\leq4$, and $f(x,y)=b^2/(\sqrt{a^2+b^2}+a)\ge b^2/9$. So \eqref{shearineq} gives $\Phi(x)+\Psi(y)\le\abs{x-y}^2+6\sqrt{f(x,y)}$. Hence the dual problem for the constraint function $\sqrt f$ is attained with the multiplier $6$.
\end{example}

For $g=\sqrt f$, the terms $\phi$ and $\psi$ can no longer be absorbed into the potentials, and the proof of Theorem~\ref{thm:mongemult} does not apply. Nevertheless, attainment still yields a Monge solution. We choose the potential $\xi$ such that
\begin{equation}\label{xichoice}
\xi(x)=\min_{y\in Y}\{\abs{x-y}+\xi(y)\}\qquad\forall x\in\R^N ,
\end{equation}
which is always possible: if $\xi$ is an optimal potential, then the right-hand side of \eqref{xichoice} is $1$-Lipschitz, coincides with $\xi$ on $Y$, and is not smaller than $\xi$, and so it is an optimal potential.

\begin{theorem}\label{thm:sqrt}
Let $\norm\cdot=\abs\cdot$ be the Euclidean norm. Let $\Omega_X$ and $\Omega_Y$ be disjoint bounded open sets with $\mu(\Omega_X)=\nu(\Omega_Y)=1$, let $\mu$ be absolutely continuous, and let $\xi$ satisfy \eqref{xichoice}. Suppose that \eqref{bdual} is attained for the cost $c(x,y)=\abs{x-y}^2$ and the constraint function $\sqrt f$. This is the case, in particular, if
\begin{equation}\label{sqrteb}
W_d(\gamma,\OO)\le\kappa\int\sqrt f\,d\gamma\qquad\text{for all }\gamma\in\Pimn .
\end{equation}
Then $c$ has a unique minimizer over $\OO$, and it is of the form $(\id,S)_\sharp\mu$, where $S$ is a Borel map which solves the Monge problem \eqref{monge}.
\end{theorem}

\begin{proof}
If \eqref{sqrteb} holds, then the dual is attained by Theorem~\ref{thm:boundary}. As before we may assume that the multiplier $K$ is non-negative, and by Lemma~\ref{lem:contpot} there are continuous functions $\Phi$ on $X$ and $\Psi$ on $Y$ with
\begin{equation}\label{sqrtdual}
\Phi(x)+\Psi(y)\le\abs{x-y}^2+K\sqrt{f(x,y)}\qquad\forall(x,y)\in X\times Y .
\end{equation}
Let $\G$ be the compact set of all $(x,y)\in X\times Y$ with $f(x,y)=0$ and equality in \eqref{sqrtdual}. By Theorem~\ref{thm:dual} and Remark~\ref{rem:any}, every minimizer $\gamma$ of $c$ over $\OO$ satisfies $\gamma(\G)=1$. We show that for $\mu$-a.e.\ $x$ there is exactly one $y$ with $(x,y)\in\G$. The theorem then follows as in the proof of Corollary~\ref{cor:twist}.

\emph{Step 1: the direction.} Since $\Omega_X$ is open and disjoint from $\Omega_Y$, it does not intersect $\overline{\Omega_Y}\supset Y$. So by \eqref{xichoice} $\xi$ is, near each point of $\Omega_X$, a minimum of functions with uniformly bounded second derivatives, and hence it is locally semiconcave in $\Omega_X$. By Alexandrov's theorem \cite[Section 6.4]{EvansGariepy}, $\xi$ has a second-order Taylor expansion at a.e.\ point of $\Omega_X$. Let $x\in\Omega_X$ be such a point and let $(x,y)\in\G$. Then $r:=\abs{x-y}>0$. Since $\xi$ is $1$-Lipschitz and $\xi(x)-\xi(y)=\abs{x-y}$, we have with $v:=(y-x)/r$
\begin{equation}\label{forward}
\xi(x+sv)=\xi(x)-s,\qquad f(x+sv,y)=0\qquad\text{for }0\le s\le r .
\end{equation}
Here $f(\cdot,y)=\abs{\cdot-y}-\xi+\xi(y)$ is considered as a function on $\R^N$; it is non-negative. As $\abs{\nabla\xi(x)}\le1$, \eqref{forward} gives $v=-\nabla\xi(x)$. So $v$ depends only on $x$.

\emph{Step 2: $\sqrt f$ along the ray.} The function $f(\cdot,y)$ has a second-order expansion at $x$, it is non-negative, and it vanishes at $x$. So $f(x+w,y)=\frac12\scal{w}{Aw}+o(\abs w^2)$ with a symmetric matrix $A\ge0$. By \eqref{forward} $\scal{v}{Av}=0$, and hence $Av=0$. Consequently,
\begin{equation}\label{sqrtsmall}
\sqrt{f(x+w,y)}=O(\abs w)\ \text{ as }w\to0,\qquad\sqrt{f(x+w_s,y)}=o(s)\ \text{ if }w_s=\pm sv+o(s),\ s\downarrow0 .
\end{equation}

\emph{Step 3: approximate differentiability of $\Phi$.} Let $P$ be the set of all $x\in\Omega_X$ at which $\xi$ has a second-order expansion and for which there is $y$ with $(x,y)\in\G$. Then $\mu(P)=1$. If $x\in P$ and $(x,y)\in\G$, then \eqref{sqrtdual}, with equality at $(x,y)$, and \eqref{sqrtsmall} give
\begin{equation}\label{upper}
\Phi(x')-\Phi(x)\le\abs{x'-y}^2-\abs{x-y}^2+K\sqrt{f(x',y)}=O(\abs{x'-x}),\qquad x'\to x,\ x'\in X .
\end{equation}
So $P=\bigcup_{k\in\N}P_k$, where $P_k$ is the set of all $x\in P$ with $\Phi(x')-\Phi(x)\le k\abs{x'-x}$ for all $x'\in X$ with $\abs{x'-x}\le1/k$. Since $\Phi$ is continuous, $P_k$ is relatively closed in $P$. We write $P_k$ as a finite union of measurable sets $P_{k,j}$ of diameter less than $1/k$. Exchanging the roles of $x$ and $x'$ we see that $\Phi$ is Lipschitz with constant $k$ on $P_{k,j}$. Let $\Phi_{k,j}$ be a Lipschitz extension of $\Phi|_{P_{k,j}}$ to $\R^N$. Then a.e.\ $x\in P_{k,j}$ is a Lebesgue density point of $P_{k,j}$ at which $\Phi_{k,j}$ is differentiable.

\emph{Step 4: the distance.} Let $x\in P_{k,j}$ be such a point, let $q:=\nabla\Phi_{k,j}(x)$, let $(x,y)\in\G$, and let $r$ and $v$ be as in Step 1. Since $x$ is a density point, for small $s>0$ there are $x_s^\pm\in P_{k,j}$ with $x_s^\pm=x\pm sv+o(s)$ as $s\downarrow0$. Then $\Phi(x_s^\pm)=\Phi(x)\pm s\scal qv+o(s)$ and $\abs{x_s^\pm-y}^2-\abs{x-y}^2=\mp2rs+o(s)$. Using these points in \eqref{upper} and applying \eqref{sqrtsmall} we obtain
\[
\pm s\scal qv\le\mp2rs+o(s).
\]
So $\scal qv\le-2r$ and $\scal qv\ge-2r$, that is, $r=-\frac12\scal qv$. Since $q$ and $v$ depend only on $x$, so does $y=x+rv$. As $\mu$ is absolutely continuous, this holds for $\mu$-a.e.\ $x$.
\end{proof}

\begin{remark}[Attainment can fail]\label{rem:limits}
The hypothesis of dual attainment in Theorem~\ref{thm:sqrt} cannot be omitted from this approach: for the cost $c(x,y)=\abs{x-y}^2$, absolute continuity of $\mu$ and $\nu$ alone is not sufficient for dual attainment, whatever constraint function is chosen. Let $\norm\cdot=\abs\cdot$, let $\mu$ be the Lebesgue measure on $(0,1)^2$, and let $E\subset(0,1)$ be a measurable set such that $E$ and its complement have positive measure in every open interval. Let $\nu$ have the conditional measures $\nu_h$ on the lines $\{x_2=h\}$, where $\nu_h$ is the uniform measure on $(2,3)$ if $h\in E$ and on $(3,4)$ if $h\notin E$. Then $\xi(x)=-x_1$ is an optimal potential, and plans in $\OO$ transport mass along horizontal lines only. On the line $\{x_2=h\}$ the cost $c=\abs{x-y}^2$ selects the monotone map, which is $T_h(s)=s+2$ if $h\in E$ and $T_h(s)=s+3$ if $h\notin E$. Suppose that the dual problem for $c$ and some $g\in C(X\times Y)$ with $\{g=0\}=\{f=0\}$ is attained, with continuous potentials $\Phi$ and $\Psi$. For a.e.\ $h$, all $s\in[0,1]$, and all $t\in\spt\nu_h$ we have $\Phi(s,h)+\Psi(t,h)\le(t-s)^2$, with equality for $t=T_h(s)$ and a.e.\ $s$. So, by continuity of $\Phi$,
\[
s^2-\Phi(s,h)=\max_{t\in\spt\nu_h}\{2st-t^2+\Psi(t,h)\}\qquad\forall s\in[0,1].
\]
This is a convex Lipschitz function of $s$ with derivative $2T_h(s)$ for a.e.\ $s$. Hence $\Phi(1,h)-\Phi(0,h)=1-2\int_0^1T_h\,ds$ is equal to $-4$ for a.e.\ $h\in E$ and to $-6$ for a.e.\ $h\notin E$, which contradicts the continuity of $\Phi$.
\end{remark}

\section*{Acknowledgements}
The authors gratefully acknowledge the support of the Natural Sciences and Engineering Research Council of Canada (NSERC) through its Discovery Grants program.

\section*{Use of generative AI.}  During the preparation of this manuscript, the authors used an AI tool solely to assist with proofreading for typographical and minor expositional errors. The authors reviewed all suggestions and take full responsibility for the mathematical content and accuracy of the paper.

\end{document}